\documentclass[sn-mathphys-num]{sn-jnl}

\usepackage{graphicx}%
\usepackage{multirow}%
\usepackage{amsmath,amssymb,amsfonts}%
\usepackage{amsthm}%
\usepackage{mathrsfs}%
\usepackage[title]{appendix}%
\usepackage{xcolor}%
\usepackage{textcomp}%
\usepackage{manyfoot}%
\usepackage{booktabs}%
\usepackage{algorithm}%
\usepackage{algorithmicx}%
\usepackage{algpseudocode}%
\usepackage{listings}%
\usepackage{geometry}
\usepackage{float}
\usepackage{bm}

\theoremstyle{thmstyleone}%
\newtheorem{theorem}{Theorem}[section]
\newtheorem{lemma}{Lemma}[section]%
\newtheorem{corollary}[theorem]{Corollary}

\theoremstyle{thmstyletwo}%
\newtheorem{remark}{Remark}%

\theoremstyle{thmstylethree}%
\newtheorem{definition}{Definition}[section]%

\def\bf{{\mathbf f}}

\def\bE{{\mathbb E}}
\def\bN{{\mathbb N}}

\def\bR{{\mathbb R}}

\def\bT{{\mathbb T}}
\def\bS{{\mathbb S}}

\def\cF{\mathcal{F}}

\def\cH{\mathcal{H}}

\def\cJ{\mathcal{J}}

\def\bb{\beta}

\def\sc{{c_*}}

\def\Td{\mathbb{T}^{\boldsymbol{d}}}
\def\bP{\mathbb{P}}

\def\bx{\boldsymbol{x}}
\def\by{\boldsymbol{y}}

\def\bn{\boldsymbol{n}}
\def\bm{\boldsymbol{m}}
\def\bk{\boldsymbol{k}}
\def\bd{\boldsymbol{d}}
\def\bl{\boldsymbol{\ell}}
\def\bt{\boldsymbol{t}}
\def\ba{\boldsymbol{a}}
\def\bb{\boldsymbol{b}}
\def\bc{\boldsymbol{c}}

\def\bs{\boldsymbol{s}}
\def\bal{\boldsymbol{\alpha}}

\def\cbHn{\mathbf{\mathcal{H}}_{\mathbf{n},\mathbf{d}}}

\def\bCm{C^{\boldsymbol{d}}_{\boldsymbol{m}}}
\def\bCn{C^{\boldsymbol{d}}_{\boldsymbol{n}}}
\def\bYn{Y^{\boldsymbol{n}}_{\boldsymbol{\ell}}}
\def\bYnt{Y^{\boldsymbol{n}'}_{\boldsymbol{\ell}'}}

\def\bYm{Y^{\boldsymbol{m}}_{\boldsymbol{k}}}

\begin{document}

\title[Random fields on the product of spheres]{Karhunen-Lo\`{e}ve expansion and regularity of isotropic random fields on the product of spheres}


\author*[1]{\fnm{Alfredo} \sur{Alegr\'ia}}\email{alfredo.alegria@uc.cl}

\author[2]{\fnm{Galatia} \sur{Cleanthous}}\email{galatia.cleanthous@mu.ie}

\author[3]{\fnm{Athanasios G.} \sur{Georgiadis}}\email{georgiaa@tcd.ie}

\affil*[1]{\orgdiv{Department of Statistics}, \orgname{Pontificia Universidad Cat\'olica de Chile}, \orgaddress{ \city{Santiago},  \country{Chile}}}

\affil[2]{\orgdiv{Department of Mathematics and Statistics}, \orgname{National University of Ireland}, \orgaddress{ \state{Maynooth}, \country{Ireland}}}

\affil[3]{\orgdiv{School of Computer Science and Statistics}, \orgname{Trinity College of Dublin}, \orgaddress{\city{Dublin}, \country{Ireland}}}


\abstract{
We establish a Karhunen--Loève type representation for isotropic random fields on products of spheres. We then study the Sobolev regularity of their sample paths, characterized by the summability of the angular power spectrum. To capture anisotropic regularity, we employ Sobolev spaces with dominating mixed smoothness. In contrast to much of the existing literature, which focuses on the covariance function, our work examines the regularity of the field itself.
Simulations on the torus and on the product of the two-dimensional sphere and the circle illustrate the theoretical results.
Finally, an application to hourly electricity demand data with daily and weekly periodicities demonstrates the practical usefulness of our approach.
}




\maketitle

\section{Introduction}

Random fields are useful for representing phenomena that evolve over a given domain, such as time, space, or both, and exhibit stochastic variability. As such, they are fundamental  in the analysis of time series, geostatistical data, and other forms of data arising from diverse branches of knowledge.

The theory of random fields on Euclidean spaces is the most extensively developed, with a vast and mature body of literature. In recent decades, there has been growing interest in extending this framework to non-Euclidean domains. This shift is driven by the need to incorporate more realistic structures, such as curvature or complex connectivity, into the modeling process. Notable contributions include works such as \cite{Stein,porcujasa,BCENP,caponera,Jeong,Fclass,ABCPW,ma_sphere2,ma_sphere1,marinucci1,Carron}, where random fields on spheres are used to model georeferenced data on the Earth's surface, as well as cosmological phenomena, and \cite{anderes,moller,Porcu_Royal,Chaudhuri}, which investigates random fields indexed by networks, with applications to event occurrences on street networks. Other interesting index sets that have been studied include balls \cite{Gball,marinucci1,leonenko}, paraboloids \cite{ACG2026}, the probability simplex \cite{ma_simplex}, and compact two-point homogeneous spaces \cite{Cleanthous2020,CPW,ma_compact}. Further generalizations to random fields indexed by broader classes of metric spaces have also been explored in \cite{MaMetric,Ma2}.  

Using product spaces as index sets is essential for modeling processes that evolve simultaneously across multiple domains, such as space and time \cite{ACGPW,EmeryProduct,GMP,guella2,menegatto1,Emery2,PorcuWhite2022}. In addition, random fields over these product spaces form the basis for modeling multivariate and non-stationary spatial processes via latent dimensions \cite{apanasovich,perrin}.  Working with product domains requires handling joint spectra and employing bivariate analytical techniques, posing challenges similar to those encountered in the transition from purely spatial to space–time processes. In general, both the dynamics and the statistical properties may vary across the individual domains that constitute the product space, requiring appropriate mathematical tools to capture these variations.

This paper focuses on random fields indexed by products of spheres. Specifically, we establish a Karhunen–Loève representation for such fields and investigate the regularity of their sample paths. Regularity properties of these fields play a key role in numerical approximation and statistical analysis. For instance, they determine the convergence rate of the truncated Karhunen--Lo\`eve expansions used for simulation, and they allow a model for data to have a different regularity along each sphere, such as the daily and the weekly cycle of a time series (see Section~\ref{sec:numerical}). Since functions of several variables may exhibit direction-dependent behavior, we employ Sobolev spaces of dominating mixed smoothness, which are well suited for capturing anisotropic regularity (allowing different degrees of smoothness in different directions).

Our contribution advances previous works in that we study the regularity of the random field itself, rather than solely the regularity of its covariance function. For instance, in the recent paper \cite{ACGPW}, we explore Gaussian random fields on the product of spheres, although the main regularity result concerns the covariance kernel. Similarly, Gaussian random fields on the sphere cross time are studied in \cite{CAP}, while \cite{CPW} considers the more general setting of products of compact manifolds with Euclidean spaces, with regularity again expressed in terms of the covariance. The covariance of an isotropic random field on the above domains is fully characterized by its isotropic covariance kernel, which is defined on $[-1,1]\times[-1,1]$ and $[-1,1]\times\bR$, respectively. 
The study of the regularity of the sample paths of a random field on a manifold, in our case the product $\bS^{d_1}\times\bS^{d_2}$, requires the use of Laplacians (or other appropriate operators), their eigenvalues and eigenfunctions, together with Karhunen--Lo\`eve representations. This provides a direct approach to the regularity of the random field itself, rather than through the regularity of its covariance kernel, while also reinforcing the previous results for covariance kernels, as in \cite{ACGPW}; see Section~\ref{sec:regularity}. Our main sources of inspiration have been two prior studies that examine regularity directly at the domain of the random fields \cite{LS,KOPP}. The work \cite{LS} investigates spherical random fields, while \cite{KOPP} extends this analysis to more general metric spaces. Our work is the first to address \textit{sample-path regularity} for random fields defined on a \textit{product} of manifolds.

The article is organized as follows. Section~\ref{S:B} introduces background material on random fields defined on products of spheres. Section~\ref{sec:kl} presents the results related to the Karhunen--Lo\`eve expansion, while Section~\ref{sec:regularity} focuses on the regularity of the sample paths.
Section~\ref{sec:numerical} presents numerical simulations illustrating the theoretical results, followed by an application to hourly electricity demand data exhibiting daily and weekly seasonality.
Section~\ref{sec:conclusion} presents concluding remarks. For clarity, the proofs of the main results are provided in the appendix.

\subsection*{Notation} 
Let us first introduce some notation that will be used throughout the paper. We denote by $\bN$ and $\bN_0$ the sets of positive and non-negative integers, respectively, and by $\bR$ the set of real numbers. Since we work on a product of two spheres, vectors and multi-indices will frequently be used and will be denoted by bold symbols. Unless otherwise stated, operations and inequalities involving such quantities are understood coordinate-wise. For instance,
$\ba+\bb:=(a_1+b_1,a_2+b_2)$, and $\ba<\bb \Leftrightarrow a_i<b_i$, for $i=1,2$. Finally, for $A,B\geq0$, we write $A\sim B$ if there exists a constant $c\geq1$, independent of $A$ and $B$, such that $c^{-1}A\leq B\leq cA$.

 
\section{Random fields on the Product of Spheres}\label{S:B}
In the present section we introduce the random fields of our interest, we collect the relevant background and present some further tools, assisting our study. Let $d\in\bN$ and denote by $\bS^d:=\{x\in\bR^{d+1}:\|x\|=1\}$ the unit sphere of $\bR^{d+1}$. Let also ${\rm d}\sigma_{d}(x)$ be its measure element, and its entire surface measure is
$$|\bS^d|=\int_{\bS^d}{\rm d}\sigma_{{d}}(x)=\frac{2\pi^{\frac{d+1}{2}}}{\Gamma(\frac{d+1}{2})},$$
where $\Gamma$ is the well-known Gamma function. The angular (geodesic) distance on the sphere is
\begin{equation}
\rho_{d}(x,y)=\arccos(x\cdot y)=\widehat{(x,y)},\quad x,y\in\bS^d,
\end{equation} 
 with $x\cdot y$ standing for the standard Euclidean dot product and $\widehat{(x,y)}\in[0,\pi]$ the angle between $x,y\in\bS^d$.

For every $\bd:=(d_1,d_2)\in\bN^2$, we denote the space of our main interest by
\begin{equation}
\Td:=\bS^{d_1}\times\bS^{d_2}=\{\bx:=(x_1,x_2):x_i\in \bS^{d_i},\;i=1,2\}.
\end{equation}
Then the (tensor) product measure on $\Td$ is ${\rm d}\sigma_{\Td}(\bx)={\rm d}\sigma_{d_1}(x_1){\rm d}\sigma_{d_2}(x_2)$, for $\bx=(x_1,x_2)\in\Td$, implying $|\Td|=|\bS^{d_1}||\bS^{d_2}|$ and as a product distance we fix
\begin{equation}
\varrho_{\Td}(\bx,\by):=\max\big\{\rho_{d_i}(x_i,y_i),i=1,2\big\},\qquad \bx=(x_1,x_2),\;\by=(y_1,y_2)\in\Td.
\end{equation}

Consider a probability space $(\Omega,\cF,\mathbb{P})$. A random field $\big\{T(\bx,\omega):\bx\in\Td,\omega\in\Omega\big\}$, is a collection of real random variables, indexed over the product of spheres $\Td$. For brevity we will denote a random field just by $\{T(\bx):\bx\in\Td\}$ (skipping the stochastic $\omega$-dependence).

In the spirit of \cite{Yadrenko} and following the corresponding studies on the positive definite functions on $\Td$ in \cite{GMP}, and on random fields in particular \cite{ACGPW}, we will say that the random field $\{T(\bx):\bx\in\Td\}$ is (wide sense) \textit{isotropic} when: it has \textit{zero mean}; $\bE(T(\bx))=0$, for every $\bx\in\Td$, it is \textit{mean square continuous};
\begin{equation}
\bE\big(|T(\bx)-T(\by)|^2\big)\longrightarrow 0,\quad\text{when}\quad\varrho_{\Td}(\bx,\by)\to0
\end{equation}
and its covariance function depends only on the coordinate distances $\rho_{d_i}(x_i,y_i)$, $i=1,2$. This means that there exist a function $g:[-1,1]^2\rightarrow\bR$, such that 
\begin{align}
K(\bx,\by)&=\text{cov}\big(T(\bx),T(\by)\big)=\bE(T(\bx)T(\by))
\nonumber
\\
&=g\big(\cos\rho_{d_1}(x_1,y_1),\cos\rho_{d_2}(x_2,y_2)\big)
=g( x_1\cdot y_1,x_2\cdot y_2),
\label{cov1}
\end{align}
for every $\bx,\;\by\in\Td$.

The function $g$ is referred as the \textit{isotropic part} of the covariance kernel $K(\bx,\by)$ of the random field $T$ \cite{GMP} and plays a crucial role in the study of random fields and positive-definite functions. Some first implications are as follows:

\begin{remark}\label{Remark1}
{\rm(a)} As in the case of a single sphere as index set, it is easy to observe that the mean square continuity implies that $(\theta_1,\theta_2) \mapsto g(\cos(\theta_1),\cos(\theta_2))$ is continuous in $[0,\pi]^2$. We will return on this soon.

{\rm(b)} By the Cauchy-Schwarz inequality we get
\begin{equation}\label{variance}
|K(\bx,\by)|\le\bE((T(\bx))^2)=g(\boldsymbol{1})<\infty,\quad\forall \bx,\;\by\in\Td,
\end{equation}
where above $\boldsymbol{1}=(1,1)$. This means that the covariance function is always finite and its maximum is the constant variance of the random field, equals with $g(\boldsymbol{1})$.
\end{remark}

\subsection*{Gegenbauer polynomials} Orthogonal polynomials vehicle the study of random fields and positive definite functions. Here, we will need Gegenbauer and Chebyshev polynomials in particular; see \cite{DaiXu,Szego}. 

Let $\lambda>0$. The Gegenbauer polynomials $\{C_{n}^{(\lambda)}(t):n\in\bN_0\}$ are the coefficients of the power series expansion of
\begin{equation}
(1-2rt+r^2)^{-\lambda}=\sum_{n=0}^{\infty}C_{n}^{(\lambda)}(t)r^n,\quad |r|<1,\;|t|\le1.
\end{equation}
For $\lambda=0$, we set $C_{n}^{(0)}(\cos\theta):=T_{n}(\cos\theta):=\cos(n\theta)$, $n\in\bN_0$, the so-called Chebyshev polynomials of the first kind.

Harmonic analysis on the sphere $\bS^{d}$ turns out to be well-supported by the theory of $C_n^{(\lambda)}$, for $\lambda:=\frac{d-1}{2}$ \citep{DaiXu}. Let $d\in\bN$ and consider the weight $w_{d}(t):=(1-t^2)^{\frac{d-2}{2}}$. The space $L^p_d:=L^p([-1,1],w_d)$, $p\ge1$, consists of all functions $f:[-1,1]\to\bR$ such that
\begin{equation}
\|f\|_{p;d}^p:=\int_{-1}^{1}|f(t)|^p w_d(t){\rm d}t<\infty.
\end{equation}
For $p=2$, $L^2_d$ is naturally equipped with the inner product
\begin{equation}
\langle f, g\rangle_{L^2_d}:=\int_{-1}^{1}f(t)g(t)w_d(t){\rm d}t,\quad f,g\in L^2_{d}.
\end{equation}

The set $\{C_n^{(\lambda)}:n\in\bN_0\}$ forms an orthogonal basis for $L^2_d$ and in particular (see \cite[Cor. 1.2.8]{DaiXu}, \cite[p. 60]{Szego} and \cite{ACGPW})
\begin{equation}\label{orthogonalityG}
\langle C_n^{(\frac{d-1}{2})},C_m^{(\frac{d-1}{2})}\rangle_{L^2_d}=\delta_{n,m}\frac{C_n^{(\frac{d-1}{2})}(1)}{a_{n,d}^2 c_d},\quad n,m\in\bN_0,
\end{equation}
where the quantities above are as follows:
\begin{equation}
\label{Gegen1}
C_n^{(\frac{d-1}{2})}(1)=
 \begin{cases}\binom{n+d-2}{n}, & d\ge2,
 \\
 1\hspace{1cm}, & d=1
 \end{cases},\quad d\in\bN
\end{equation}
\begin{equation}
\label{cd}
c_d:=\Big(\int_{-1}^{1}w_d(t){\rm d}t\Big)^{-1}=\frac{\Gamma\big(\frac{d+1}{2}\big)}{\sqrt{\pi}\Gamma\big(\frac{d}{2}\big)}=\frac{|\bS^{d-1}|}{|\bS^d|},\quad d\in\bN,\quad(|\bS^{0}|:=|\{\pm1\}|=2)
\end{equation}
and finally the parameter $a_{n,d}$ is defined so that to unify all cases
\begin{equation}\label{an}
a_{n,d}=
\begin{cases}
\sqrt{\frac{2n+d-1}{d-1}},\;d\ge2
\\
1\hspace{1.3cm},\;d=1,n=0
\\
\sqrt{2}\hspace{1cm},\;d=1,n\neq0
\end{cases}
,\quad n\in\bN_0, d\in\bN.
\end{equation}

\subsection*{Spherical harmonics} 

Let $d\in\bN$. A homogeneous polynomial on $\bR^{d+1}$ of degree $n\in\bN_0$ is every function of the form $P(x)=\sum_{|\alpha|=n}p_{\alpha}x^{\alpha}$, $x\in\bR^{d+1}$, for some $p_{\alpha}\in\bR$, $\alpha\in\bN_0^{d+2}$. A function $f$ is referred as harmonic when its value under the Laplace operator is zero:
\begin{equation}
\Delta f=\sum_{i=1}^{d+1}\partial_i^2 f\equiv 0.
\end{equation}

The space $\mathcal{H}_n^{d+1}$, $n\in\bN_0$, of spherical harmonics is the linear space of harmonic homogeneous polynomials of degree $n$ restricted to the unit sphere $\bS^d$. This class is of fundamental importance in many scientific areas. We collect here some properties that could be found for example in \cite{DaiXu}. Orthogonal polynomials of different degrees are orthogonal with respect to the inner product
\begin{equation}
\label{innerSd}
\langle f,g\rangle_{\bS^d}:=\int_{\bS^d}f(x)g(x){\rm d}\sigma_{d}(x),
\end{equation}
and we can decompose $L^2(\bS^d)$ as their direct sum:
\begin{equation}
L^2(\bS^d)=\bigoplus_{n=0}^{\infty}\cH_n^{d+1}.
\end{equation}

We turn on the dimension of the spaces $\cH_{n}^{d+1}$. Of course $\dim \cH_0^{d+1}=1$ and $\dim\cH_1^{d+1}=d+1$, for every $d\in\bN$. For $d=1$ we have the usual Fourier basis $\{\cos(n\theta),\sin(n\theta)\}$ and thus $\dim\cH_n^2=2$, for every $n\in\bN$.

When $d\ge2$ and $n\ge2$ the dimension of $\cH_n^{d+1}$ is given by $\dim\cH_n^{d+1}=\binom{n+d}{n}-\binom{n+d-2}{n-2}$, see \cite[(1.1.5)]{DaiXu}, which in turn finally equals to
\begin{equation}\label{dimCa}
\dim\cH_n^{d+1}=C_n^{(\frac{d-1}{2})}(1)a_{n,d}^2,
\end{equation}
see (\ref{an}), and by the above discussion, the last expression holds for every $d\in\bN$, $n\in\bN_0$. Let now $\{Y^n_{\ell}:\ell=1,\dots,\dim\cH_n^{d+1}\}$ be an orthonormal basis for $\big(\cH_n^{d+1},\frac{{\rm d}\sigma_{d}}{|\bS^d|}\big)$, i.e.
\begin{equation}\label{sphericalorthogonality}
\frac{1}{|\bS^d|}\int_{\bS^d}Y^n_{\ell}(x)Y^n_{\ell'}(x){\rm d}\sigma_{d}(x)=\delta_{\ell,\ell'}.
\end{equation}
The celebrated \textit{addition formula}, \cite[(1.2.3)]{DaiXu}, can transfer a big part of Functional Analysis on the sphere to the study of Gegenbauer polynomials: for all $x,y\in\bS^d$, $n\in\bN_0$,
\begin{equation}
\label{additionformula}
\sum_{\ell=1}^{\dim\cH_n^{d+1}}Y^n_{\ell}(x)Y^n_{\ell}(y)=a_{n,d}^2 C^{(\frac{d-1}{2})}_n(x\cdot y)=\frac{\dim\cH_n^{d+1}}{C_n^{(\frac{d-1}{2})}(1)}C^{(\frac{d-1}{2})}_n(x\cdot y).
\end{equation}
One last tool for the connection of the sphere with the interval $[-1,1]$ is the important Funk-Hecke formula \cite[Theorem 1.2.9]{DaiXu}. Let $d\in\bN$ and $f\in L^1_d$. Then, for all $y\in\bS^d$, 
\begin{equation}\label{FHsphere}
\int_{\bS^d}f( x\cdot y){\rm d}\sigma_{d}(x)=|\bS^{d-1}|\int_{-1}^{1}f(t)w_{d}(t){\rm d}t.
\end{equation}
The polar (spherical) coordinates on $\bR^{d+1}$ take the form
\begin{equation}
x=r\xi,\quad r\ge0,\;\xi\in\bS^d.
\end{equation}
In these new coordinates, the Laplace-Beltrami operator $\Delta_{0,d}$ on the sphere, i.e. the spherical part of $\Delta$, is connected with $\Delta$ by
\begin{equation}
\Delta=\frac{\partial^2}{\partial r^2}+\frac{d}{r}\frac{\partial}{\partial r}+\frac{1}{r^2}\Delta_{0,d}.
\end{equation}
Two core properties of the spherical harmonics and the Laplace-Beltrami operator are listed below.
\begin{remark}
{\rm (a)} Let $n\in\bN_0$ and $Y_n\in\cH_n^{d+1}$. Then
\begin{equation}
\label{eigenfunctions}
\Delta_{0,d}Y_n=-n(n+d-1)Y_n,
\end{equation}
i.e. the spherical harmonics are eigenfunctions of $\Delta_{0,d}$ and the corresponding eigenvalues are $\lambda_n=-n(n+d-1)$.

{\rm (b)} The operator $L:=-\Delta_{0,d}$ is non-negative, self-adjoint and the sphere $(\bS^d,\rho_{d},{\rm d}\sigma_{d},L)$ as a metric measure space associated with an operator, falls into the framework of \cite{GKPproduct}, where regularity spaces have been studied on product spaces.
\end{remark}

\subsection*{On the product setting} 

The expression (\ref{cov1}) of the isotropic part of the covariance kernel of an isotropic random field motivates the study of $[-1,1]^2$. Let $\bd:=(d_1,d_2)\in\bN^2$. For the several properties we will use below we refer to \cite[Section 4]{GKPproduct}. We set the weight
\begin{equation}
w_{\bd}(\bt):=w_{d_1}(t_1)w_{d_2}(t_2),\quad \bt=(t_1,t_2)\in[-1,1]^2.
\end{equation}
Then, the space $L^p_{\bd}:=L^p([-1,1]^2,w_{\bd})$, $p\ge1$, is defined as the set of functions $f:[-1,1]^2\to\bR$ such that
\begin{equation}\label{Lpweighted}
\|f\|^p_{p,\bd}:=\iint_{[-1,1]^2}|f(\bt)|^p w_{\bd}(\bt){\rm d}t_1{\rm d}t_2<\infty,
\end{equation}
For $p=2$, $L^2_{\bd}$ is a Hilbert space associated with the inner product
\begin{equation}
\langle f,g\rangle_{2,\bd}:=\iint_{[-1,1]^2}f(\bt)g(\bt)w_{\bd}(\bt){\rm d}t_1{\rm d}t_2,\quad f,g\in L^2_{\bd}.
\end{equation}
The set
\begin{equation}\label{Geg2}
\big\{\bCn:=C_{n_1}^{(\frac{d_1-1}{2})}\otimes C_{n_2}^{(\frac{d_2-1}{2})},\quad \bn=(n_1,n_2)\in\bN_0^2\big\}
\end{equation}
is an orthogonal basis of $L^2_{\bd}$ and in particular, by (\ref{orthogonalityG}), we get
\begin{equation}\label{orthogonalityGproduct}
\langle \bCn,\bCm\rangle_{2, \bd}=\delta_{\bn,\bm}\frac{\bCn(\boldsymbol{1})}{\ba_{\bn,\bd}^2 \bc_{\bd}}=:\delta_{\bn,\bm}\bc_{\bd,\bn}^2,\quad \bn,\bm\in\bN_0^2,
\end{equation}
where $\boldsymbol{1}=(1,1)$, $\ba_{\bn,\bd}:=a_{n_1,d_1}a_{n_2,d_2}$ and $\bc_{\bd}:=c_{d_1}c_{d_2}$.

On the product of spheres $\Td$, this yields the consequences described below. We consider the spaces  
\begin{equation}
\cbHn:=\cH_{n_1}^{d_1+1}\otimes \cH_{n_2}^{d_2+1},\quad \bn=(n_1,n_2)\in\bN_0^2.
\end{equation} 
Then, we set for every $\bn=(n_1,n_2)\in\bN_0^2$ and $\bl=(\ell_1,\ell_2)\in\bN^2$, such that $\ell_i=1,\dots,\dim\cH_{n_i}^{d_i+1}$ what we could refer as \textit{tensor harmonics}
\begin{equation}\label{def:tensorharmonic}
\bYn:=Y_{n_1}^{\ell_1}\otimes Y_{n_2}^{\ell_2};\qquad\text{i.e.}\qquad \bYn(\bx)=Y_{n_1}^{\ell_1}(x_1) Y_{n_2}^{\ell_2}(x_2),\quad \bx=(x_1,x_2)\in\Td.
\end{equation}
Thanks to (\ref{sphericalorthogonality}), this implies that
\begin{equation}
\label{tensororthogonality}
\frac{1}{|\Td|}\iint_{\Td}\bYn(\bx)\bYm(\bx){\rm d}\sigma_{\Td}(\bx)=\delta_{\bn,\bm}\delta_{\bl,\bk}.
\end{equation}
Therefore, the set $\{\bYn:\bn\in\bN_0^2:\ell_i=1,\dots,\dim\cH_{n_i}^{d_i+1},i=1,2\}$ is an orthonormal basis of $\big(\cbHn,\frac{{\rm d}\sigma_{\Td}}{|\Td|}\big)$, for every $\bn\in\bN_0^2$. The dimension of each of them will be denoted by
\begin{equation}
\label{dimfull}
h(\bn,\bd):=\dim\cbHn= (\dim\cH_{n_1}^{d_1+1})(\dim\cH_{n_2}^{d_2+1}),\quad \bn\in\bN_0^2.
\end{equation}

Their union, for every $\bn\in\bN_0^2$, is an orthonormal basis of $\big(L^2(\Td),\frac{{\rm d}\sigma_{\Td}}{|\Td|}\big)$ and
\begin{equation}
L^2(\Td)=\bigoplus_{\bn\in\bN_0^2}\cbHn.
\end{equation}
The addition formula for the tensor harmonics takes the following form, thanks to (\ref{additionformula}): for every $ \bx,\by\in\Td$ and $\bn\in\bN_0^2$, it holds that
\begin{equation}
\label{additionformulatensor}
\sum_{\ell_1=1}^{\dim\cH_{n_1}^{d_1+1}}\sum_{\ell_2=1}^{\dim\cH_{n_2}^{d_2+1}}\bYn(\bx)\bYn(\by)=\frac{h(\bn,\bd)}{\bCn(\boldsymbol{1})} \bCn( x_1\cdot y_1,x_2\cdot y_2).
\end{equation}
The Funk-Hecke formula, has its corresponding analogue in $\Td$.
\begin{lemma}
\label{FHlemma}
Let $\bd\in\bN^2$, $f\in L^1_{\bd}$ and $\by\in\Td$. Then,
\begin{equation}\label{FHproduct}
\iint_{\Td}f(x_1\cdot y_1,x_2\cdot y_2){\rm d}\sigma_{\Td}(\bx)=|\mathbb{T}^{\bd-\boldsymbol{1}}|\iint_{[-1,1]^2}f(\bt)w_{\bd}(\bt){\rm d}\bt.
\end{equation}
\end{lemma}
The proof of the Lemma has been placed in the appendix for reasons of completeness, although we want to highlight that essential ideas have already been used in the proof of Lemma 2.2. in \cite{GMP}.


\section{Karhunen-Lo\`{e}ve Expansion}
\label{sec:kl}

The main aim of the section is to derive a product analogue of Karhunen-Lo\`{e}ve expansion on $\Td$. We will overall develop the product version of \cite[Section 5]{Yadrenko} on the product of spheres. We start with the following notion.

Consider an isotropic random field, $\{T(\bx):\bx\in\Td\}$,   with covariance kernel $K$ and isotropic part $g$ as in (\ref{cov1}). We define its \textit{covariance operator} as
\begin{align}
\label{covop}
G_{T}\varphi(\bx)&:=\iint_{\Td}K(\bx,\by)\varphi(\by){\rm d}\sigma_{\Td}(\by)
\\
&=\iint_{\Td}g(x_1\cdot y_1,x_2\cdot y_2)\varphi(\by){\rm d}\sigma_{\Td}(\by),
\nonumber
\end{align}
for every $\varphi\in L^2(\Td)$ and $\bx\in\Td$. 

We are interested in the eigenvalues of $G_T$ and the behavior of the isotropic part $g$ would be instrumental for our purpose. Let $p\geq1$. Then, as we mention in Remark \ref{Remark1}(a), the function $g(\cos\theta_1,\cos\theta_2)$ is continuous on $[0,\pi]^2$. Then, by a simple change of variables,
\begin{equation}
\|g\|_{p,\bd}^p=\iint_{[0,\pi]^2}|g(\cos\theta_1,\cos\theta_2)|^p(\sin\theta_1)^{d_1-1}(\sin\theta_2)^{d_2-1}{\rm d}(\theta_1){\rm d}(\theta_2)<\infty,
\end{equation}
which means that $g\in L^p_{\bd}$, for every $p\ge1$. By \cite[Theorem 2.8]{GMP} we get
\begin{equation}\label{gisofirst}
g(\bt)=\sum_{\bn\in\bN_0^2}\hat{g}_{\bn}\bCn(\bt),\quad\text{where}\;\;\hat{g}_{\bn}=\bc_{\bn,\bd}^{-2}\langle g,\bCn\rangle_{2,\bd},
\end{equation}
with the convergence, not only on $L^2_{\bd}$, but also absolutely and uniformly. 

Our first result reads as follows.
\begin{theorem}
\label{Th:1}Let $\{T(\bx):\bx\in\Td\}$ be an isotropic mean square continuous random field on $\Td$, with covariance kernel $K$, isotropic part $g$ and covariance operator $G_T$. Then, for every $\bn\in\bN_0^2$ and $\bl=(\ell_1,\ell_2)$, such that $\ell_i=1,\dots,\dim\cH_{n_i}^{d_i+1}$, $i=1,2$, the tensor harmonic $\bYn$, as in (\ref{def:tensorharmonic}), is an eigenfunction of $G_T$, i.e. 
\begin{equation}\label{gn}
G_T \bYn=g_{\bn}\bYn\quad\text{where}\;\;\;g_{\bn}:=\frac{|\mathbb{T}^{\bd-\boldsymbol{1}}|}{\bCn(\boldsymbol{1})}\langle g,\bCn\rangle_{2,\bd}.
\end{equation}
\end{theorem}
Note for clarity that above the vector difference equals $\bd-\boldsymbol{1}=(d_1-1,d_2-1)$. The proof has been placed in the Appendix for streamlining the exposition of the study. 

Let us highlight that Theorem \ref{Th:1} together with \cite[Theorem 2.8]{GMP} asserts that the isotropic part $g$ can be expressed as
\begin{equation}\label{giso}
g(\bt)=\frac{1}{|\Td|}\sum_{\bn\in\bN_0^2}g_{\bn}\frac{\bCn(\bt)}{\bCn(\boldsymbol{1})}h(\bn,\bd),
\end{equation}
where the convergence is absolute and uniform and the coefficients satisfy
\begin{equation}\label{gisoconditions}
g_{\bn}\ge0\quad\text{and}\;\;\sum_{\bn\in\bN_0^2}g_{\bn}h(\bn,\bd)<\infty.
\end{equation}
 Moreover, such a representation would be available also by Mercer's theorem. Note further that (\ref{gn})-(\ref{gisoconditions}) fit exactly as the product analogue of \cite[Section 5]{Yadrenko}. Note finally that the sequence $\{g_{\bn}\}_{\bn}$ is commonly referred to as the angular power spectrum of the random field.

The next result is a \textit{Karhunen-Lo\`{e}ve}-type theorem on $\Td$.
\begin{theorem}
\label{Th:2} Let $\{T(\bx):\bx\in\Td\}$ be an isotropic mean square continuous random field as in Theorem \ref{Th:1}. Then,
\begin{equation}\label{KL0}
T(\bx)=\frac{1}{\sqrt{|\Td|}}\sum_{\bn\in\bN_0^2}\sum_{\ell_1=1}^{\dim\cH_{n_1}^{d_1+1}}\sum_{\ell_2=1}^{\dim\cH_{n_2}^{d_2+1}}a_{\bn,\bl}\bYn(\bx),\quad \bx\in\Td,
\end{equation}
with convergence in the $L^{2}(\Omega)$-sense for every $\bx\in\Td$ and in the $L^2(\Td\times \Omega)$-sense. Precisely, the coefficient random variables $a_{\bl,\bn}$ are given by
\begin{equation}
a_{\bn,\bl}=\frac{1}{\sqrt{|\Td|}}\iint_{\Td}T(\bx)\bYn(\bx){\rm d}\sigma_{\Td}(\bx),
\end{equation}
have zero mean, are uncorrelated, and in particular
\begin{equation}\label{uncorrelated}
\bE(a_{\bn,\bl}a_{\bn',\bl'})=\delta_{\bn\bn'}\delta_{\bl\bl'}g_{\bn}.
\end{equation}
\end{theorem} 
This proof appears in the Appendix, too. 
\vspace{0.2cm}

Let us further highlight that in \cite[Theorem 5.1]{ACGPW} we derive the rate of convergence of finite truncations of random fields admitting the expansion \eqref{KL0}. Theorem~\ref{Th:2} now establishes that the Karhunen--Lo\`eve-type expansion \eqref{KL0} is valid \textit{for every} isotropic mean square continuous random field on $\bT^{\bd}$. Thus, the approximation result of \cite[Theorem 5.1]{ACGPW} applies, in particular, to the general class of isotropic mean square continuous random fields considered here, providing a theoretical foundation for their finite-dimensional approximation and, consequently, for their simulation and use in applications. In Section~\ref{sec:numerical}, we also investigate numerically the convergence of finite truncations, illustrating the theoretical approximation rates through simulations.

\section{Regularity} 
\label{sec:regularity}

We study the Sobolev regularity of random fields on $\Td$, extending the results of \cite{LS} to product domains. More precisely, we characterize their regularity in stochastic Sobolev spaces of dominating mixed smoothness. As explained below, this implies Sobolev regularity of the sample paths almost surely. To our knowledge, this is the first work addressing sample-path Sobolev regularity for random fields on a product of manifolds; results concerning the regularity of the covariance kernel on products of spheres can be found in \cite{ACGPW}.

Following the ideas of \cite{GKPproduct,LS,KOPP}, we define the following operator.
\begin{definition}
Let $\bs=(s_1,s_2)\in\bR^2$. The operator $\cJ_{\bs}$ acting on functions $f:\Td\to\bR$ is defined as
\begin{equation}
\cJ_{\bs}:=(I-\Delta_{0,d_1})^{s_1/2}\otimes(I-\Delta_{0,d_2})^{s_2/2}.
\end{equation}
\end{definition} 
Note that above with $I$ we denoted the identity operator and by $\Delta_{0,d_i}$ the Laplace-Beltrami operator on the sphere $\bS^{d_i}$, $i=1,2$, as presented in Section \ref{S:B}. Such operators have been explored in \cite{GKPproduct} and can successfully measure the smoothness of a (deterministic) function. 

We are now ready to define our smoothness spaces, suitable for random fields on the product space $\Td$.
\begin{definition}
Let $T(\bx,\omega)$ be a random field on $\Td$ and $\bs=(s_1,s_2)\in\bR^2$. We say that $T$ belongs to the stochastic Sobolev space of dominating mixed smoothness $\bs$, $L^2(\Omega,H_2^{\bs}(\Td))$, when
\begin{equation}\label{Sobolevnorm}
\|T\|_{H_2^{\bs}}^2:=\bE\big(\|\cJ_{\bs} T\|_2^2\big)=\bE\Big(\iint_{\Td}|\cJ_{\bs} T(\bx)|^2{\rm d}\sigma_{\Td}(\bx)\Big)<\infty.
\end{equation}
\end{definition}
\begin{remark}
Let us list a couple remarks on regularity spaces.

{\rm(a)} A random field $T\in L^2(\Omega,H_2^{\bs}(\Td))$ satisfies (\ref{Sobolevnorm}). Therefore, the integral
$$\iint_{\Td}|\cJ_{\bs} T(\bx)|^2{\rm d}\sigma_{\Td}(\bx)$$
converges $\bP$-almost surely. Consequently, the sample paths
$$
\bx\mapsto T(\bx,\omega)\in H_2^{\bs}(\Td)
\qquad\text{for almost every }\omega\in\Omega,
$$
establishing their almost-sure Sobolev regularity.

{\rm (b)} Note that $L^2(\Omega,H_2^{(0,0)}(\Td))=L^2(\Omega,L^2(\Td))$, i.e. the space of random fields such that
$$\bE\Big(\iint_{\Td}|T(\bx)|^2{\rm d}\sigma_{\Td}(\bx)\Big)<\infty.$$
Of course every isotropic mean square continuous random field belongs to $L^2(\Omega,\Td)$, thanks, for example, to (\ref{variance}). 

{\rm (c)} The definition of the smoothness through the Laplace-Beltrami operator could be now considered as somewhat standard. We refer the reader to \cite{CGP,CGW25} for some discussion on this. Note further that Lang and Schwab in \cite[Theorem 4.6]{LS} follow such an approach for the case of random fields on the sphere. 

{\rm (d)} The mixed-Sobolev norm above is exactly the $L^2$-norm of the ``derivative"  (or more precisely the differential operator) $\cJ_{\bs}T(\bx,\omega)$, on the product measure space $(\Td\times \Omega,{\rm d}\sigma_{\Td}\otimes {\rm d}\bP)$.

{\rm (e)} The smoothness spaces $H^{\bs}$ of (deterministic) functions and distributions used above, are commonly known as Bessel potential spaces, here with dominating mixed smoothness. These have a long tradition in mathematical analysis, see for example \cite{CG2022,Schmeisser,ST,Triebel-1} and have been used in Statistics, signal processing and more. 
\end{remark}

Our main aim in this section is to characterize when the random fields of our interest are in $ L^2(\Omega,H_2^{\bs}(\Td))$. We proceed to the main regularity result.
\vspace{0.2cm}

\begin{theorem}
\label{Th:3} Let $\{T(\bx,\omega):\bx\in\Td\}$ be an isotropic mean square continuous random field on $\Td$, having a Karhunen-Lo\`{e}ve expansion as in (\ref{KL0}), isotropic part as in (\ref{giso}) and let $\bs\in\bR^2$. Then, $T\in L^2(\Omega,H_2^{\bs}(\Td))$ if, and only if, 
\begin{equation}
\sum_{\bn\in\bN_0^2}g_{\bn}\prod_{i=1}^{2}(n_i+1)^{2s_i+d_i-1}<\infty.
\end{equation}
In this case, its Sobolev norm satisfies
\begin{align}
\|T\|_{H_2^{\bs}}^2&=\sum_{\bn\in\bN_0^2}g_{\bn}h(\bn,\bd)\prod_{i=1}^{2}(1+n_i(n_i+d_i-1))^{s_i}
\nonumber\\
&\sim \sum_{\bn\in\bN_0^2}g_{\bn}\prod_{i=1}^{2}(n_i+1)^{2s_i+d_i-1}.
\label{Hsnorm}
\end{align}
\end{theorem}
The proof can be found in the Appendix.

\subsection*{Connection with recent literature}

Let us relate our results to recent literature. In \cite{ACGPW}, we studied isotropic random fields on the product of spheres, as here, but regularity was investigated through the isotropic part $g:[-1,1]^2\to\bR$ of the covariance kernel, as in \eqref{giso}. As a real-valued function, the mixed smoothness of $g$ can be studied via Sobolev spaces of dominating mixed smoothness on $[-1,1]^2$.

For $\bm\in\bN_0^2$, a function $f:[-1,1]^2\to\bR$ belongs to the Sobolev space of dominating mixed smoothness $DW^{\bm}$ if
\begin{equation}
\|f\|_{DW^{\bm}}^2
:=\sum_{\bk\le\bm}\big\|\partial^{\bk}f\big\|^2_{2,\bd+2\bk}<\infty.
\end{equation}
Equivalently, $\partial^{(k_1,k_2)}f$ belongs to the weighted Lebesgue space $L^2_{(d_1+2k_1,d_2+2k_2)}$ defined in \eqref{Lpweighted}, for every $0\le k_i\le m_i$, $i=1,2$.

Using the representation of the isotropic part $g$ in terms of the angular power spectrum, \cite[Theorem~3.2 and (5.12)]{ACGPW} yields, for every $\bm\in\bN_0^2$,
\begin{equation}\label{DWm}
\|g\|^2_{DW^{\bm}}
\sim
\sum_{\bn\in\bN_0^2}g_{\bn}^2
\prod_{i=1}^{2}(n_i+1)^{2m_i+d_i-1}.
\end{equation}

The correspondence between the regularity of a random field on its direct domain and that of its covariance has been established for very general metric spaces in \cite[Theorem~4.6]{KOPP}. In our setting, we derive the following result in the same spirit.
\vspace{0.2cm}

\begin{corollary}
\label{C:1} Let $\{T(\bx,\omega):\bx\in\Td\}$ be an isotropic mean square continuous random field on $\Td$ and let $g$ be its isotropic part as in (\ref{giso}). 

{\rm (a)} Let $\bs\in(0,\infty)^2$ and assume that $T\in L^2(\Omega,H_2^{\bs}(\Td))$. Then $g\in DW^{\bm}$, for every $\bm\in\bN_0^2$ such that $\bm\le 2\bs+\frac{\bd-\boldsymbol{1}}{2}.$

{\rm (b)} Let $\bm\in\bN_0^2$ such that $\bm>\frac{\bd}{2}$ and assume that $g\in DW^{\bm}$. Then $T\in L^2(\Omega,H_2^{\bs}(\Td))$ for every $\boldsymbol{0}<\bs<\frac{1}{2}\big(\bm-\frac{\bd}{2}\big)$.
\end{corollary}

The proof has been placed in the Appendix.

\vspace{0.2cm}

Finally, we conclude the theoretical part of this study by applying a recent
continuity result of Kr\"atschmer and Urusov
\cite{KratschmerUrusov2023}. Applying \cite[Theorem~1.1]{KratschmerUrusov2023}
to the real-valued random field $T(\bx)$, $\bx\in\Td$ (see also
\cite[Section~3]{KratschmerUrusov2023}), yields the following result.

Let $M,p>0$ and $q>|\bd|=d_1+d_2$, and assume that
\begin{equation}\label{Holder}
\bE\big(|T(\bx)-T(\by)|^p\big)
\le M\varrho_{\Td}(\bx,\by)^q,
\qquad \bx,\by\in\Td.
\end{equation}
Then, for every
$
0<\beta<\frac{q-|\bd|}{p},
$
there exists a constant $0<c<\infty$ such that, for every at most countable
subset $S\subset\Td$,
$$
\bE\left[
\sup_{\substack{\bx,\by\in S\\ \bx\neq\by}}
\left(
\frac{|T(\bx)-T(\by)|}
{\varrho_{\Td}(\bx,\by)^\beta}
\right)^p
\right]
\le cM.
$$
Furthermore, combining this with
\cite[Corollary~1.2]{KratschmerUrusov2023}, we obtain, for every $\delta>0$,
$$
\bE\left[
\sup_{\substack{\bx,\by\in S\\
\varrho_{\Td}(\bx,\by)\le\delta}}
|T(\bx)-T(\by)|^p
\right]
\le c(M)\delta^{\beta p}.
$$

Finally, let us highlight that in \cite[Theorem~4.3]{ACGPW} we provide
sufficient conditions for Gaussian random fields on $\Td$ to satisfy the
Kolmogorov--Chentsov-type condition \eqref{Holder} for integer values of $p$.

\section{Numerical Experiments} \label{sec:numerical}

This section illustrates the results of the paper with simulations in Section~\ref{subsec:simulation} and with a data example in Section~\ref{subsec:data}. In both cases $d_1,d_2\in\{1,2\}$ and we use an angular power spectrum of product type,
\begin{equation}\label{eq:prodspec}
g_{\bn}=c\,(\tau_1+n_1)^{-\alpha_1}(\tau_2+n_2)^{-\alpha_2},\qquad \bn=(n_1,n_2)\in\bN_0^2,
\end{equation}
with $c,\tau_1,\tau_2>0$ and $\alpha_i>d_i$, $i=1,2$. With this choice the series in Theorem~\ref{Th:3} factorizes, and the theorem gives $T\in L^2(\Omega,H_2^{\bs}(\Td))$ if and only if $s_i<s_i^*:=(\alpha_i-d_i)/2$, $i=1,2$. Thus $s_1^*$ and $s_2^*$ describe the regularity of $T$ in each sphere.

For $d_i\in\{1,2\}$, the dimensions in \eqref{dimCa} are $\dim\cH^{2}_n=h_1(n)$ and $\dim\cH^{3}_n=h_2(n)$, with $h_1(0)=1$, $h_1(n)=2$ for $n\ge1$, and $h_2(n)=2n+1$. 
For brevity, we denote by $P_n^{(d)}$ the normalized Gegenbauer polynomial $G_n^{(\frac{d-1}{2})}$, as in \eqref{giso}; i.e., $P^{(1)}_n(\cos\theta)=\cos(n\theta)$ on $\bS^1$, while $P^{(2)}_n$ is the Legendre polynomial on $\bS^2$.
 Taking $c=|\Td|/(Z_1Z_2)$, with $Z_i=\sum_{n\ge0}h_{d_i}(n)(\tau_i+n)^{-\alpha_i}$, the expansion \eqref{giso} becomes
\begin{equation}\label{eq:schoenberg}
\operatorname{cov}\bigl(T(\bx),T(\by)\bigr)=\sum_{n_1,n_2\ge0} b^{(1)}_{n_1}b^{(2)}_{n_2}\,P^{(d_1)}_{n_1}\bigl(\cos\rho_{d_1}(x_1,y_1)\bigr)\,P^{(d_2)}_{n_2}\bigl(\cos\rho_{d_2}(x_2,y_2)\bigr),
\end{equation}
where $b^{(i)}_n=h_{d_i}(n)(\tau_i+n)^{-\alpha_i}/Z_i$. Since $\sum_{n}b^{(i)}_n=1$, the field $T$ has unit variance.

\subsection{Simulation}\label{subsec:simulation}

We consider $\bT^{(1,1)}=\bS^1\times\bS^1$ and $\bT^{(2,1)}=\bS^2\times\bS^1$, that is, $\bd=(1,1)$ and $\bd=(2,1)$. In all cases we take $\tau_1=\tau_2=5$ and we choose $\alpha_i=d_i+2s_i^*$, so that each case is determined by the critical indices $(s_1^*,s_2^*)$.

By Theorem~\ref{Th:2}, the coefficients $a_{\bn,\bl}$ in \eqref{KL0} are uncorrelated with variances $g_{\bn}$. To simulate a Gaussian field we take them as independent $\mathcal N(0,g_{\bn})$ random variables and truncate the sum in \eqref{KL0}. We use real orthonormal bases, so that the coefficients and the field are real.

On $\bS^1$, with angle $\phi\in[0,2\pi)$, the basis of $\cH_n^2$ is given by $1$ if $n=0$, and by $\sqrt2\cos(n\phi)$ and $\sqrt2\sin(n\phi)$ if $n\ge1$. On $\bS^2$, with spherical coordinates $(\vartheta,\psi)$, the basis of $\cH_n^3$ is given by
$$
Y_{n,0}(\vartheta,\psi)=\widetilde P_n^0(\cos\vartheta),\qquad
Y^{c}_{n,m}(\vartheta,\psi)=\sqrt2\,\widetilde P_n^m(\cos\vartheta)\cos(m\psi),
$$
$$
Y^{s}_{n,m}(\vartheta,\psi)=\sqrt2\,\widetilde P_n^m(\cos\vartheta)\sin(m\psi),
$$
for $1\le m\le n$, where $\widetilde P^m_n$ are the associated Legendre functions normalized so that these functions are orthonormal in $L^2\bigl(\bS^2,{\rm d}\sigma_2/|\bS^2|\bigr)$. The tensor harmonics in \eqref{KL0} are the products of these functions. We write $\bx=(\phi_1,\phi_2)$ on $\bT^{(1,1)}$ and $\bx=(x_1,\phi)$, with $x_1\in\bS^2$, on $\bT^{(2,1)}$.

\begin{figure}[!htbp]
\centering
\includegraphics[width=0.99\textwidth]{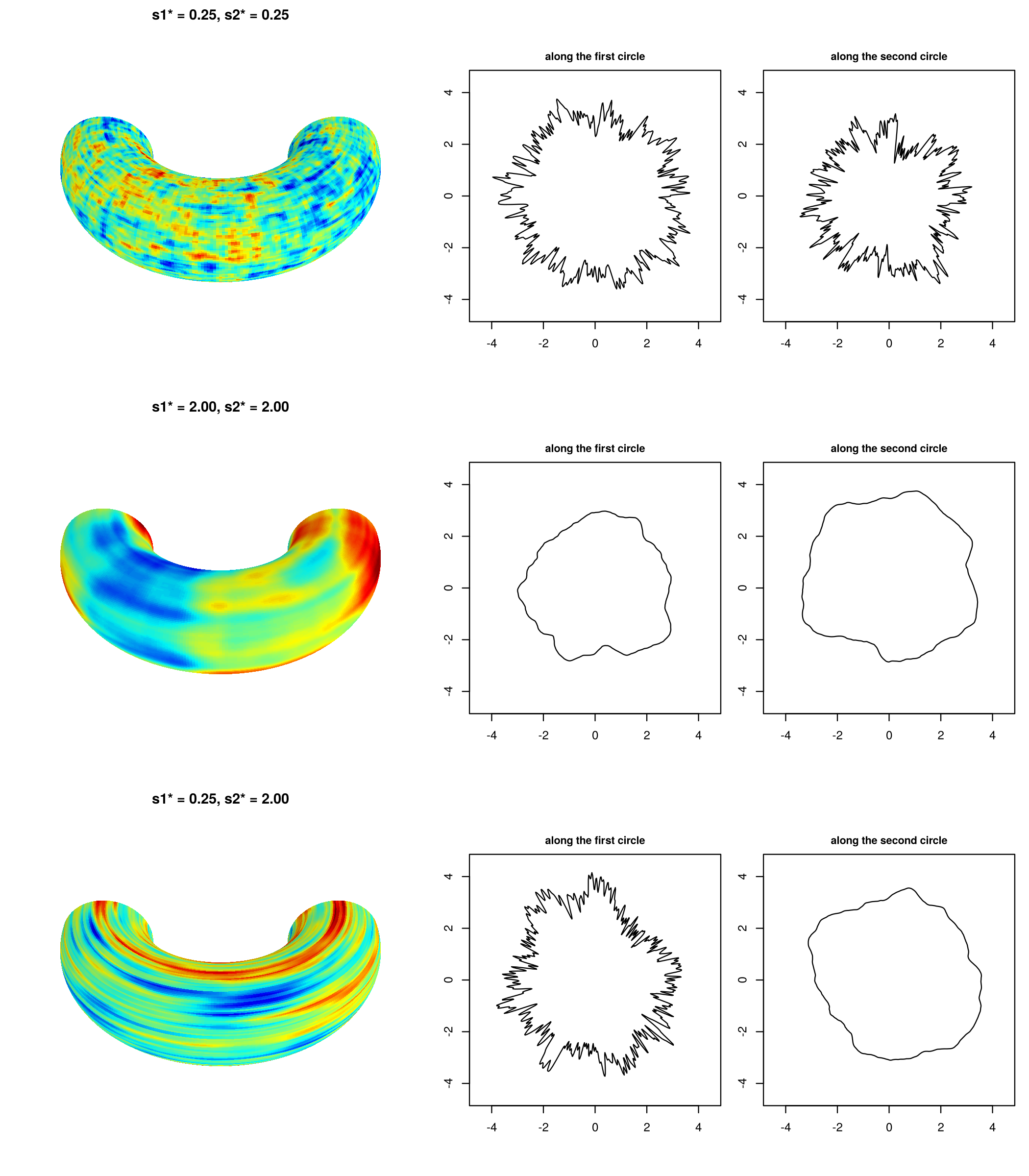}
\caption{Realizations on $\bT^{(1,1)}$ (half of the surface) and their sections along each circle. From top to bottom, $(s_1^*,s_2^*)=(0.25,0.25)$, $(2,2)$ and $(0.25,2)$.}
\label{fig:torus}
\end{figure}

\begin{figure}[!htbp]
\centering
\includegraphics[width=0.99\textwidth]{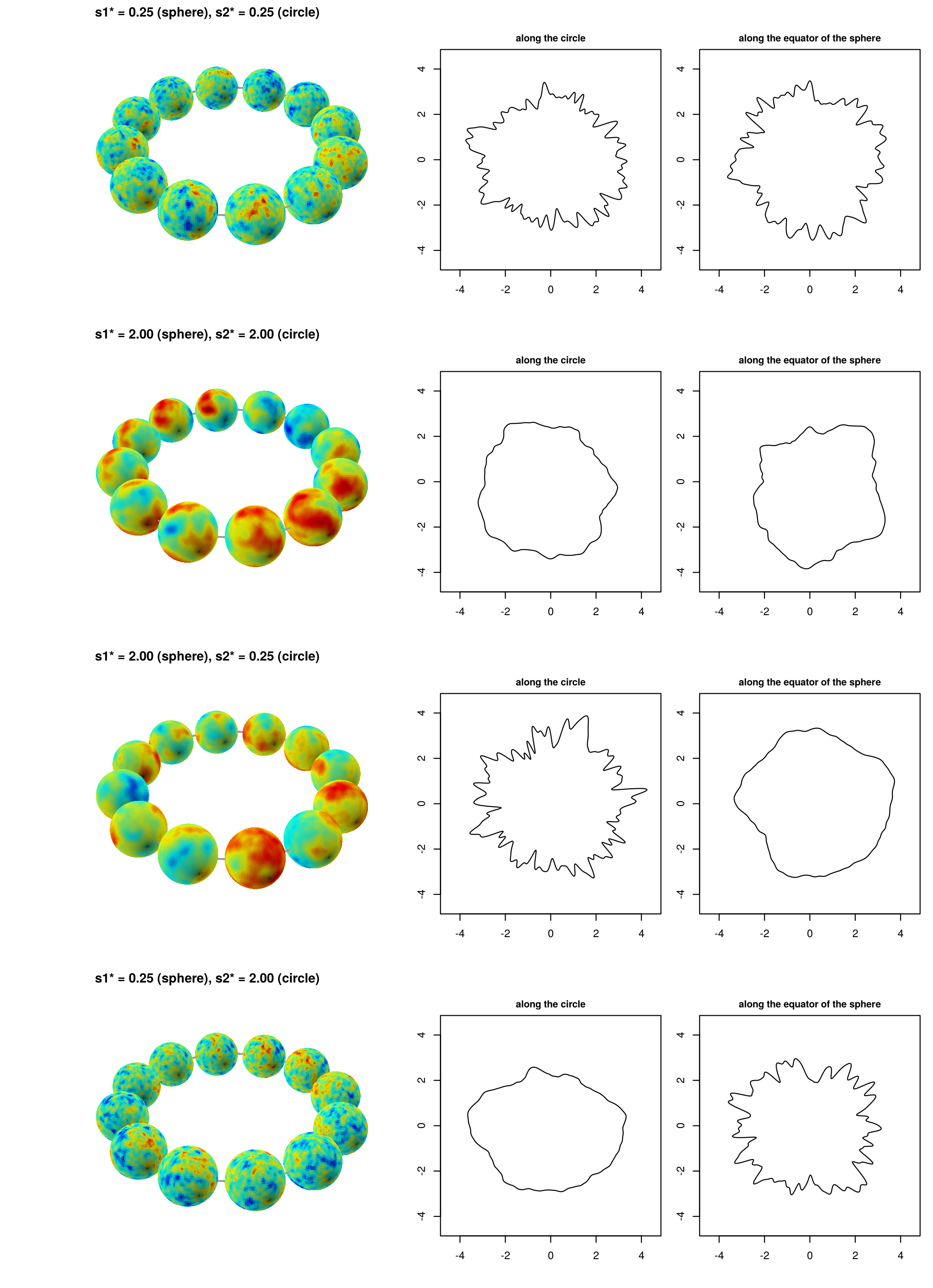}
\caption{Realizations on $\bS^2\times\bS^1$ and their sections along the circle and along the equator of the sphere. Each sphere shows $T(\cdot,\phi_j)$, $\phi_j=2\pi j/12$, $j=0,\dots,11$.}
\label{fig:orbit}
\end{figure}

Figure~\ref{fig:torus} shows realizations on $\bT^{(1,1)}$ truncated at $n_1,n_2\le200$, together with the sections $3+0.5\,T(\cdot,\phi_2)$ and $3+0.5\,T(\phi_1,\cdot)$. Figure~\ref{fig:orbit} shows realizations on $\bT^{(2,1)}$ truncated at degree $60$ in each factor, drawn as the spheres $T(\cdot,\phi_j)$ placed at the points $\phi_j=2\pi j/12$ of the circle, together with the sections $3+0.5\,T(x_1,\cdot)$ along the circle, for a fixed $x_1\in\bS^2$, and $3+0.5\,T(\cdot,\phi)$ along the equator of $\bS^2$, for a fixed $\phi$. In both figures, a factor with $s^*=0.25$ gives erratic sections and a factor with $s^*=2$ gives smooth sections, and when $s_1^*\neq s_2^*$ both behaviors appear in the same realization.

\begin{figure}[!htbp]
\centering
\includegraphics[width=\textwidth]{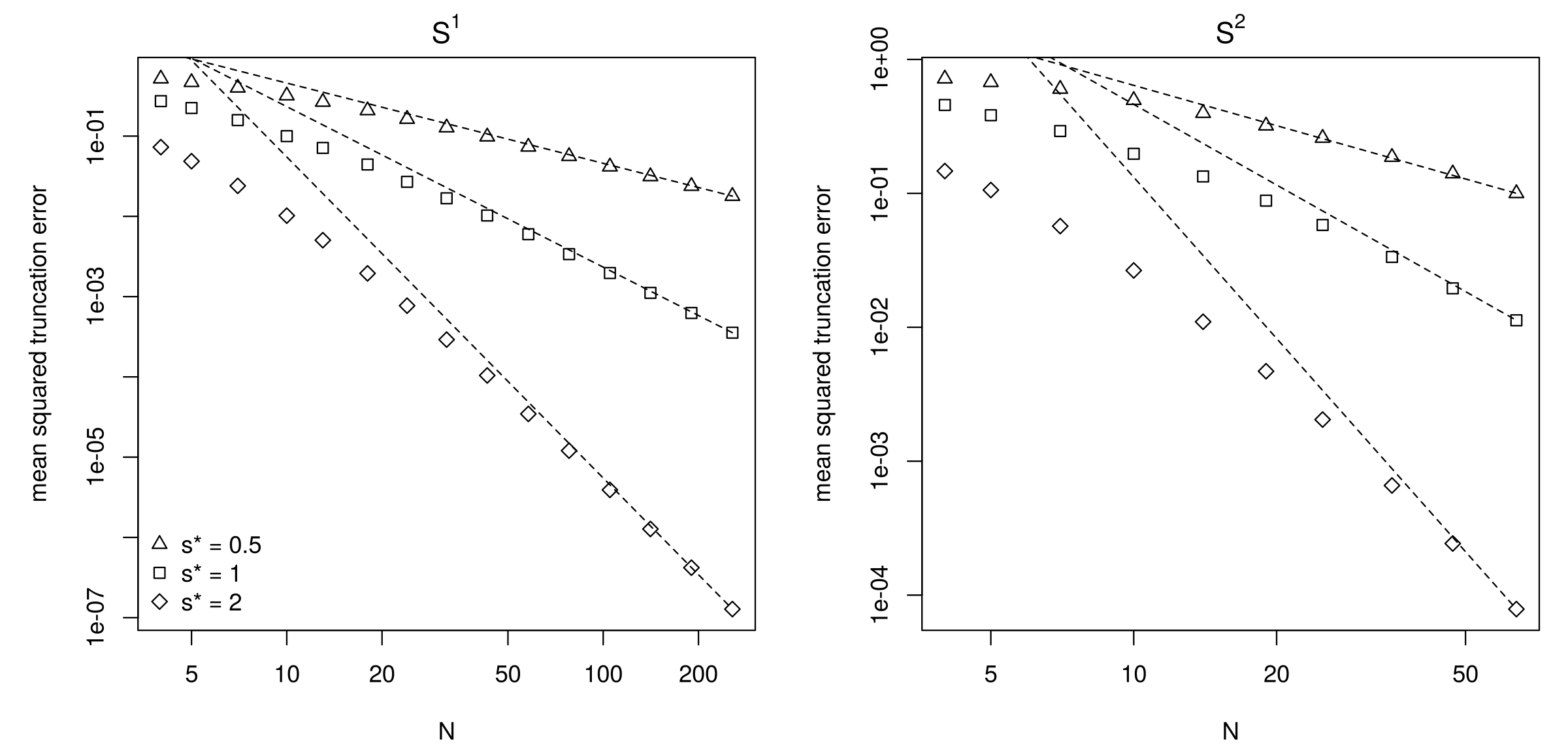}
\caption{Monte Carlo estimates of the mean squared truncation error in $\bS^1$ (left) and $\bS^2$ (right), in logarithmic scale. The dashed lines have slope $-2s_i^*$.}
\label{fig:trunc}
\end{figure}

We now study the error produced by the truncation of \eqref{KL0}. Let $T_{N_1,N_2}$ denote the sum in \eqref{KL0} restricted to $n_i\le N_i$, $i=1,2$, and let $B_i(N)=\sum_{n\le N}b^{(i)}_n\in(0,1]$. The proof of Theorem~\ref{Th:2} gives
\begin{equation}\label{eq:trunc}
\bE\,|T(\bx)-T_{N_1,N_2}(\bx)|^2=1-B_1(N_1)B_2(N_2)\le\bigl(1-B_1(N_1)\bigr)+\bigl(1-B_2(N_2)\bigr),\qquad \bx\in\Td,
\end{equation}
and, since $h_{d_i}(n)\sim(n+1)^{d_i-1}$ (see the proof of Theorem~\ref{Th:3} and \cite[Section 5]{ACGPW}),
$$
1-B_i(N)=\frac{1}{Z_i}\sum_{n>N}h_{d_i}(n)(\tau_i+n)^{-\alpha_i}\sim\sum_{n>N}(n+1)^{d_i-1-\alpha_i}\sim N^{d_i-\alpha_i}=N^{-2s_i^*},
$$
as $N\to\infty$. 
Hence the mean square truncation error in each factor decays at a rate given by the corresponding critical index. We verify this rate by simulation. For $d_i=1,2$ and $s_i^*=0.5,1,2$, we simulate 300 realizations of $T_{N_{\mathrm{ref}},10}$, where the factor $\bS^{d_i}$ is truncated at $N_{\mathrm{ref}}=4000$ if $d_i=1$ and $N_{\mathrm{ref}}=300$ if $d_i=2$, and the other factor is a circle truncated at $10$. At 20 random points we compute the squared difference between this field and the field truncated at $N<N_{\mathrm{ref}}$ in $\bS^{d_i}$, and we average over points and realizations. Figure~\ref{fig:trunc} shows these Monte Carlo estimates against $N$ in logarithmic scale. For large $N$ the estimates follow lines of slope $-2s_i^*$, as predicted.

\subsection{Application to Hourly Electricity Demand} \label{subsec:data}

We consider the electricity demand in the state of Victoria (Australia) from 2012 to 2014, together with the temperature in Melbourne and an indicator of public holidays (data set \texttt{vic\_elec} of the \texttt{R} package \texttt{tsibbledata}). The data are recorded every 30 minutes, which gives 52\,608 observations, and we average them within each hour of local time, which gives an hourly series with $n=26\,301$ observations, since the three days with the change to daylight saving time have 23 hours. The demand is measured in thousands of MWh. The last four weeks, corresponding to December 2014, are kept for the evaluation of predictions.

Electricity demand has a daily periodicity, due to the different activity during the day and the night, and a weekly periodicity, due to the different activity on working days and weekends. 
A time series with a daily and a weekly cycle can be seen as the restriction of a random field on $\bT^{(1,1)}\times\bR$ to the curve
$$
t\longmapsto\bigl(\phi_d(t),\phi_w(t),t\bigr)=\Bigl(\frac{2\pi\,\mathrm h(t)}{24},\ \frac{2\pi\,\mathrm{hw}(t)}{168},\ t\Bigr),
$$
where $\mathrm h(t)\in\{0,\dots,23\}$ is the hour of the day and $\mathrm{hw}(t)\in\{0,\dots,167\}$ is the hour of the week. We write the demand at time $t$ as
$$
Y(t)=\mu(t)+Z(t)+\varepsilon(t),
$$
where $\varepsilon$ is a white noise with variance $\eta^2$. The mean $\mu(t)$ is a linear combination of the functions $\cos\bigl(k\phi_d(t)\bigr)$ and $\sin\bigl(k\phi_d(t)\bigr)$, $k=1,\dots,8$, which describe the daily cycle, of the functions $\cos\bigl(k\phi_w(t)\bigr)$ and $\sin\bigl(k\phi_w(t)\bigr)$, $k=1,\dots,10$, which describe the weekly cycle, of the holiday indicator, and of a natural cubic spline of the temperature. The case $k=7$ is omitted in the weekly terms, since $7\phi_w(t)$ and $\phi_d(t)$ differ by a multiple of $2\pi$ and the corresponding functions coincide. The temperature term accounts for the increase of the demand on cold and hot days, due to heating and air conditioning, so that $Z$ describes the variation of the demand that is not explained by the calendar and the temperature. The random field $Z$ is Gaussian with covariance
$$
\operatorname{cov}\bigl(Z(t),Z(t')\bigr)=\sigma^2\,c_1\bigl(\rho_1(\phi_d(t),\phi_d(t'))\bigr)\,c_2\bigl(\rho_1(\phi_w(t),\phi_w(t'))\bigr)\,\exp\Bigl(-\frac{|t-t'|}{\lambda}\Bigr),
$$
where $c_i(\theta)=\sum_{n\ge0}b^{(i)}_n\cos(n\theta)$, $i=1,2$, with $b^{(i)}_n$ as in \eqref{eq:schoenberg} and $\bd=(1,1)$. The product of the first two factors is the covariance \eqref{eq:schoenberg} of an isotropic random field on $\bT^{(1,1)}$ with spectrum \eqref{eq:prodspec}, and the exponential factor accounts for the loss of correlation over long time lags, since the series is not exactly periodic. As above, the critical indices $s_1^*=(\alpha_1-1)/2$ and $s_2^*=(\alpha_2-1)/2$ describe the regularity of the daily and of the weekly component. We refer to this model as the $\bT^{(1,1)}\times\bR$ model. Since $n$ is large, the parameters are estimated by block likelihood \cite{caragea}, that is, by maximizing the sum of the Gaussian log-likelihoods of consecutive blocks of four weeks, and the coefficients of $\mu$ are estimated by generalized least squares.

\begin{figure}[!htbp]
\centering
\includegraphics[width=\textwidth]{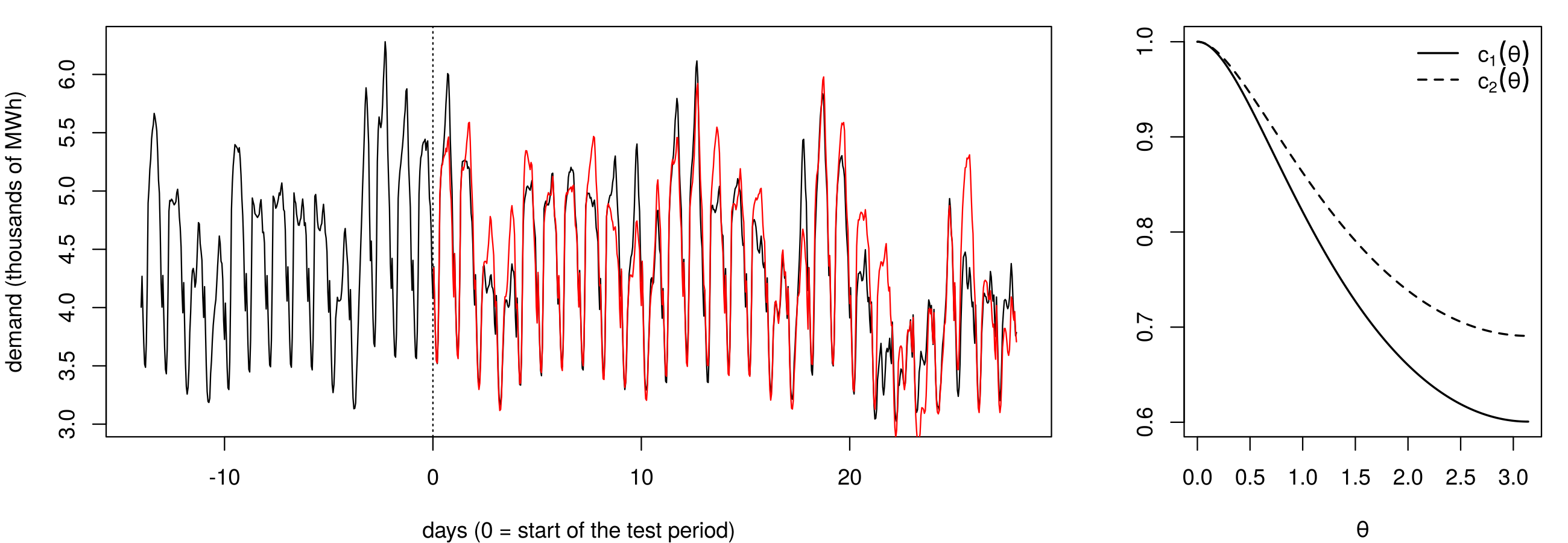}
\caption{Left, hourly demand in the last two weeks of the training period and in the test period (black), with the day-ahead predictions of the $\bT^{(1,1)}\times\bR$ model (red). Right, estimated functions $c_1(\theta)$ (solid line) and $c_2(\theta)$ (dashed line) for $\theta\in[0,\pi]$.}
\label{fig:vic}
\end{figure}

The estimates are $\hat s_1^*=2.16$ and $\hat s_2^*=1.63$, with $\hat\tau=(2.06,1.30)$, $\hat\sigma^2=0.67$ and $\hat\lambda=1305$ hours, while $\hat\eta^2$ is negligible. Hence the daily profile is smoother than the weekly component, which is consistent with the abrupt changes between working days and weekends. Thus the model describes each periodic component with its own regularity, illustrating the relevance of the mixed smoothness framework developed in Section~\ref{sec:regularity}. Figure~\ref{fig:vic} shows the estimated functions $c_1$ and $c_2$.

For each of the 28 days of the test period, at midnight we predict the demand at the next 24 hours, that is, at the horizons $h=1,\dots,24$ hours, with the $\bT^{(1,1)}\times\bR$ model, by kriging from the four previous weeks and with the parameters fixed at their estimates. We compare with the seasonal naive predictor, which uses the value at the same hour of the previous week, and with a regression with the same mean $\mu$ and ARIMA$(2,0,1)$ errors fitted to the eight previous weeks. Table~\ref{tab:vic} reports the root mean squared errors over all the horizons $h=1,\dots,24$ and over the short horizons $h=1,\dots,6$. The $\bT^{(1,1)}\times\bR$ model reduces the error by 45\% with respect to the seasonal naive predictor and by 28\% with respect to the regression with ARIMA errors. 
Hence a random field on a product of spheres, with a separate regularity for each periodic component, gives a practical model for the prediction of time series with two periodic components. 
The left panel of Figure~\ref{fig:vic} shows the observed demand in the test period together with the predictions of the $\bT^{(1,1)}\times\bR$ model.

\begin{table}[!htbp]
\centering
\caption{Root mean squared error (thousands of MWh) of the day-ahead predictions in December 2014.}
\begin{tabular}{lccc}
\toprule
horizons & $\bT^{(1,1)}\times\bR$ model & seasonal naive & regression + ARIMA\\
\midrule
$h=1,\dots,24$ & 0.288 & 0.524 & 0.400\\
$h=1,\dots,6$ & 0.074 & 0.181 & 0.119\\
\bottomrule
\end{tabular}
\label{tab:vic}
\end{table}

\section{Concluding Remarks}
\label{sec:conclusion}

We established a Karhunen--Lo\`eve representation for random fields indexed by a product of spheres. We also investigated the regularity of the sample paths using Sobolev spaces of mixed smoothness, thereby accounting for the fact that different regularity behaviors may arise across the individual spheres forming the product space. These results may be useful for the simulation and estimation of such random fields in applied contexts. In Section~\ref{sec:numerical}, the regularity indices govern the truncation error of the simulations, and they describe the different regularity of the daily and the weekly cycle of electricity demand in a model with good predictive performance.

A main limitation of our framework is the assumption of isotropy, which may be restrictive for applications exhibiting strong spatial heterogeneity or preferred directions, such as global temperature fields on the Earth. Such applications require more anisotropic structures, which fall beyond the scope of the present work.

Our results have the potential to be combined with the study of objects with stochastically varying boundaries, in a manner similar to that of \cite{hansen} and \cite{kent}. Extending the results presented in this paper to the context of vector-valued random fields also represents a promising direction for future research.

Another direction for future research is to extend our Karhunen--Lo\`eve representation and sample-path regularity results to random fields on products of more general metric measure spaces. A starting point is the approach of Kerkyacharian et al.~\cite{KOPP}, as the main analytical tools needed for this extension are already available
in \cite{CGK26,GKPproduct,GN18}.

\bmhead{Acknowledgements} 
The authors sincerely thank the Editor and the three anonymous referees for their valuable comments and suggestions, which have significantly improved the manuscript. Alfredo Alegría acknowledges funding from the National Agency for Research and Development of Chile through grant ANID Fondecyt 1251154.

\section*{Declarations}

\textbf{Conflict of interest}  The authors do not have any financial or non financial interests that are directly or indirectly related to the work submitted for publication.

\begin{appendices}
\section{Proofs}

In this section we are placing the proofs of our results. We start with the product Funk-Hecke formula.
\begin{proof}
(of Lemma \ref{FHlemma}). By the assumption $f\in L^1_{\bd}$ the right hand side in (\ref{FHproduct}) is finite. By Fubini's theorem
$$
\infty>\iint_{[-1,1]^2}f(\bt)w_{\bd}(\bt){\rm d}\bt=\int_{-1}^{1}\Big(\int_{-1}^{1}|f(\bt)|w_{d_2}(t_2){\rm d}t_2\Big)w_{d_1}(t_1){\rm d}t_1.$$
Therefore: 

$\bullet$ The integral $\int_{-1}^{1}|f(\bt)|w_{d_2}(t_2){\rm d}t_2$ is finite and thus $f(t_1,\cdot)\in L^1_{d_2}$, for every $t_1\in[-1,1]$.

$\bullet$ The function $F:[-1,1]\to\bR$, with
$$F(t_1):=\int_{-1}^{1}f(t_1,t_2)w_{d_2}(t_2){\rm d}t_2\in L^1_{d_1}.$$

By (\ref{FHsphere}), applied successively in $F$ on $\bS^{d_1}$ and $f$ on $\bS^{d_2}$, we get that the right hand side of (\ref{FHproduct}) equals
\begin{align*}
|\mathbb{T}^{\bd-\boldsymbol{1}}|\int_{-1}^{1}F(t_1)w_{d_1}(t_1){\rm d}(t_1)&=|\bS^{d_2-1}|\int_{\bS^{d_1}}F(x_1\cdot y_1){\rm d}\sigma_{\bS^{d_1}}(x_1)
\\
&=\int_{\bS^{d_1}}|\bS^{d_2-1}|\int_{-1}^{1}f(x_1\cdot y_1,t_2)w_{d_2}(t_2){\rm d}t_2\sigma_{\bS^{d_1}}(x_1)
\\
&=\int_{\bS^{d_1}}\int_{\bS^{d_2}}f(x_1\cdot y_1,x_2\cdot y_2){\rm d}\sigma_{\bS^{d_2}}(x_2){\rm d}\sigma_{\bS^{d_1}}(x_1),
\end{align*}
and the proof is complete.
\end{proof}

We proceed now to the theorems in Section 3.
\begin{proof}
(of Theorem \ref{Th:1}). Let $\bx=(x_1,x_2),\;\by=(y_1,y_2)\in\Td$. Then, by (\ref{gisofirst}),
\begin{equation*}
g(x_1\cdot y_1,x_2\cdot y_2)=\sum_{\bm\in\bN_0^2}\hat{g}_{\bm}\bCm(x_1\cdot y_1,x_2\cdot y_2),
\end{equation*}
where
\begin{equation}
\label{prth11}
\hat{g}_{\bm}=\bc_{\bm,\bd}^{-2}\langle g,\bCm\rangle_{2,\bd}.
\end{equation}

We replace in (\ref{covop}) and, for $\varphi=\bYn$, we take
\begin{align}
G_{T}\bYn(\bx)&=\sum_{\bm\in\bN_0^2}\hat{g}_{\bm}\iint_{\Td}\bCm(x_1\cdot y_1,x_2\cdot y_2)\bYn(\by){\rm d}\sigma_{\Td}(\by).
\end{align}
By (\ref{Geg2}) and \cite[Theorem 1.2.9]{DaiXu}, we extract
\begin{align}\label{prth12}
\iint_{\Td}\bCm(x_1\cdot y_1,x_2\cdot y_2)&\bYn(\by){\rm d}\sigma_{\Td}(\by)
\\
&=\prod_{i=1}^{2}\int_{\bS^{d_i}}C_{m_i}^{(\frac{d_i-1}{2})}(x_i\cdot y_i)Y^{n_i}_{\ell_i}(y_i){\rm d}\sigma_{\bS^{d_i}}(y_i)
\nonumber
\\
&=\prod_{i=1}^{2}\frac{|\bS^{d_i-1}|}{C_{n_i}^{(\frac{d_i-1}{2})}(1)}
\langle C_{m_i}^{(\frac{d_i-1}{2})}C_{n_i}^{(\frac{d_i-1}{2})}\rangle_{2,d_i} Y^{n_i}_{\ell_i}(x_i)
\nonumber
\\
&=\delta_{\bn,\bm}\frac{|\bT^{\bd-\boldsymbol{1}}|}{\bCn(1)} \bc_{\bn,\bd}^2
 \bYn(\bx)
\nonumber
\end{align}
Then, combining (\ref{prth11})-(\ref{prth12}), we arrive at
$$G_{T}\bYn(\bx)=\frac{|\bT^{\bd-\boldsymbol{1}}|}{\bCn(1)} \langle g,\bCm\rangle_{2,\bd}
 \bYn(\bx),$$
 and the proof is complete.

\end{proof}

We proceed to prove the Karhunen-Lo\`{e}ve expansion.
\begin{proof}
(Of Theorem \ref{Th:2}).  We start by observing that, thanks to Cauchy-Schwarz inequality, for every $\bx\in\Td$, it holds $\bE(|T(\bx)|)\le(\bE((T(\bx))^2))^{1/2}=\sqrt{g(\boldsymbol{1})}<\infty$, in the light of (\ref{variance}). Therefore, Fubini's theorem and the zero mean assumption on the random field confirm
\begin{align*}
\bE(a_{\bn,\bl})&=\frac{1}{\sqrt{|\Td|}}\bE\Big(\iint_{\Td}T(\bx)\bYn(\bx){\rm d}\sigma_{\Td}(\bx)\Big)
\\
&=\frac{1}{\sqrt{|\Td|}}\iint_{\Td}\bE(T(\bx))\bYn(\bx){\rm d}\sigma_{\Td}(\bx)=0.
\end{align*}
Let $\bn,\bn'\in\bN_0^2$ and $\bl,\bl'$ such that $\ell_i=1,\dots,\dim\cH_{n_i}^{d_i+1}$ and $\ell'_i=1,\dots,\dim\cH_{n_i'}^{d_i+1}$, $i=1,2$. Then,
\begin{align*}
\bE(a_{\bn\bl}a_{\bn'\bl'})&=\frac{1}{|\Td|}\iint_{\Td}\iint_{\Td}\bE(T(\bx)T(\by))\bYn(\bx)\bYnt(\by){\rm d}\sigma_{\Td}(\bx){\rm d}\sigma_{\Td}(\by)
\\
&=\frac{1}{|\Td|}\iint_{\Td}\Big(\iint_{\Td}K(\bx,\by)\bYn(\bx){\rm d}\sigma_{\Td}(\bx)\Big)\bYnt(\by){\rm d}\sigma_{\Td}(\by)
\\
&=\frac{1}{|\Td|}\iint_{\Td}G_T\bYn(\by)\bYnt(\by){\rm d}\sigma_{\Td}(\by)
\\
&=\frac{g_{\bn}}{|\Td|}\iint_{\Td}\bYn(\by)\bYnt(\by){\rm d}\sigma_{\Td}(\by)
\\
&=\delta_{\bn\bn'}\delta_{\bl\bl'}g_{\bn},
\end{align*}
where we used successively (\ref{cov1}), (\ref{covop}), Theorem \ref{Th:1} and (\ref{tensororthogonality}). Just to add that the above change of the order between integration and expectation can be justified by (\ref{variance}) and the Cauchy-Schwarz inequality $\|\bYn\|_{L^1(\Td)}\le \sqrt{|\Td|}\|\bYn\|_{L^{2}(\Td)}=|\Td|<\infty$.
\vspace{0.2cm} 

It remains to prove the convergence in the mean square sense, i.e. on $L^2(\Omega)$. Let $N\in\bN$ and denote by
\begin{align}
\label{truncated}
T_N(\bx)&:=\frac{1}{\sqrt{|\Td|}}\sum_{|\bn|=0}^{N}\sum_{\ell_1=1}^{\dim\cH_{n_1}^{d_1+1}}\sum_{\ell_2=1}^{\dim\cH_{n_2}^{d_2+1}}a_{\bn,\bl}\bYn(\bx)
\\
&=:\frac{1}{\sqrt{|\Td|}}\sum_{|\bn|=0}^{N}\sum_{\bl}a_{\bn\bl}\bYn(\bx),\quad \bx\in\Td.
\nonumber
\end{align}
We will show that
\begin{equation}\label{msconvergence}
\bE\big(\big(T(\bx)-T_{N}(\bx)\big)^2\big)\longrightarrow0,\quad\text{when}\;N\to\infty.
\end{equation}
By the linearity of expectation, we have
\begin{equation}\label{prKL1}
\bE\big(\big(T(\bx)-T_{N}(\bx)\big)^2\big)=\bE((T(\bx))^2)-2\bE(T_N(\bx)T(\bx))+\bE((T_N(\bx))^2).
\end{equation}
First, by (\ref{variance}), we have
\begin{equation}
\label{prKL2}
\bE((T(\bx))^2)=g(\boldsymbol{1}).
\end{equation}
About the last expectation in (\ref{prKL1}),
\begin{align}
\label{prKL3}
\bE((T_N(\bx))^2)&=\frac{1}{|\Td|}\sum_{|\bn|=0}^{N}\sum_{\bl}\sum_{|\bn'|=0}^{N}\sum_{\bl'}\bE(a_{\bn\bl}a_{\bn'\bl'})\bYn(\bx)\bYnt(\bx)
\\
&=\frac{1}{|\Td|}\sum_{|\bn|=0}^{N}g_{\bn}\sum_{\bl}\bYn(\bx)\bYn(\bx)
\nonumber\\
&=\frac{1}{|\Td|}\sum_{|\bn|=0}^{N}g_{\bn}h(\bn,\bd),
\nonumber
\end{align}
thanks to (\ref{uncorrelated}) and the tensor addition formula (\ref{additionformulatensor}).

For the middle term in (\ref{prKL1}), we have
$$T(\bx)T_N(\bx)=\frac{1}{|\Td|}\sum_{|\bn|=0}^{N}\sum_{\bl}\iint_{\Td}T(\by)T(\bx)\bYn(\by)\bYn(\bx){\rm d}\sigma_{\Td}(\by).$$
Therefore, with the same arguments as above, we get
\begin{align}
\label{prKL4}
\bE(T(\bx)T_N(\bx))&=\frac{1}{|\Td|}\sum_{|\bn|=0}^{N}\sum_{\bl}\iint_{\Td}\bE(T(\by)T(\bx))\bYn(\by)\bYn(\bx){\rm d}\sigma_{\Td}(\by)
\\
&=\frac{1}{|\Td|}\sum_{|\bn|=0}^{N}\sum_{\bl}\iint_{\Td}K(\bx,\by)\bYn(\by){\rm d}\sigma_{\Td}(\by)\bYn(\bx)
\nonumber\\
&=\frac{1}{|\Td|}\sum_{|\bn|=0}^{N}\sum_{\bl}G_T\bYn(\bx)\bYn(\bx)
\nonumber\\
&=\frac{1}{|\Td|}\sum_{|\bn|=0}^{N}g_{\bn}\sum_{\bl}\bYn(\bx)\bYn(\bx)
=\frac{1}{|\Td|}\sum_{|\bn|=0}^{N}g_{\bn} h(\bn,\bd).
\nonumber
\end{align}

Combining (\ref{prKL1})-(\ref{prKL4}), we extract
\begin{align*}
\bE\big(\big(T(\bx)-T_{N}(\bx)\big)^2\big)&=g(\boldsymbol{1})-\frac{1}{|\Td|}\sum_{|\bn|=0}^{N}g_{\bn} h(\bn,\bd)\longrightarrow0,\quad \text{when}\;\;N\to\infty,
\end{align*}
as the series tail in (\ref{giso}). The proof is complete.
\end{proof}

We pass to the proof of our regularity result.

\begin{proof}
(Of Theorem \ref{Th:3}).  Let $\{T(\bx,\omega)\}$ as assumed, together with its isotropic part in (\ref{giso}) and Karhunen-Lo\`{e}ve expansion (\ref{KL0}). We have
\begin{equation*}
T(\bx)=\frac{1}{\sqrt{|\Td|}}\sum_{\bn\in\bN_0^2}\sum_{\ell_1=1}^{\dim\cH_{n_1}^{d_1+1}}\sum_{\ell_2=1}^{\dim\cH_{n_2}^{d_2+1}}a_{\bn,\bl}\bYn(\bx),\quad \bx\in\Td.
\end{equation*}
Recall also from (\ref{eigenfunctions}) that $Y^{n_i}_{\ell_i}$ are eigenfunctions of $\Delta_{0,d_i}$ with eigenvalues $\lambda_{n_i}=-n_i(n_i+d_i-1)$. This case is what we use to refer as a discrete spectrum of an operator. By the spectral theorem, see for example \cite[Section 4]{GKPproduct}, the action of $\cJ_{\bs}$ on $T$ takes the following form,
\begin{equation*}
\cJ_{\bs}T(\bx)=\frac{1}{\sqrt{|\Td|}}\sum_{\bn\in\bN_0^2}\sum_{\ell_1=1}^{\dim\cH_{n_1}^{d_1+1}}\sum_{\ell_2=1}^{\dim\cH_{n_2}^{d_2+1}}a_{\bn,\bl}\prod_{i=1}^{2}(1+n_i(n_i+d_i-1))^{s_i/2}\bYn(\bx),\quad \bx\in\Td.
\end{equation*}
Recall that $\bYn/\sqrt{|\Td|}$ forms an orthonormal basis for $L^2(\Td)$, as it is expressed in (\ref{tensororthogonality}).
By Plancherel's theorem, the $L^2$-norm of the above is as follows:
\begin{equation*}
\|\cJ_{\bs}T\|_{L^2(\Td)}^2=\sum_{\bn\in\bN_0^2}\sum_{\ell_1=1}^{\dim\cH_{n_1}^{d_1+1}}\sum_{\ell_2=1}^{\dim\cH_{n_2}^{d_2+1}}a_{\bn,\bl}^2\prod_{i=1}^{2}(1+n_i(n_i+d_i-1))^{s_i}.
\end{equation*}
Taking expectations, and bearing in mind (\ref{uncorrelated}), we extract
\begin{align*}
\|T\|_{H^{\bs}_2}^2&=\bE\big(\|\cJ_{\bs}T\|_{L^2(\Td)}^2\big)
\\
&=\sum_{\bn\in\bN_0^2}\sum_{\ell_1=1}^{\dim\cH_{n_1}^{d_1+1}}\sum_{\ell_2=1}^{\dim\cH_{n_2}^{d_2+1}}\bE(a_{\bn,\bl}^2)\prod_{i=1}^{2}(1+n_i(n_i+d_i-1))^{s_i}.
\\
&=\sum_{\bn\in\bN_0^2}g_{\bn}h(\bn,\bd)\prod_{i=1}^{2}(1+n_i(n_i+d_i-1))^{s_i}.
\end{align*}
Of course $(1+n_i(n_i+d_i-1))^{s_i}\sim (n_i+1)^{2s_i}$, $i=1,2$ and $h(\bn,\bd)\sim \prod_{i=1}^{2}(n_i+1)^{d_i-1}$, as it has been observed in \cite[Section 5]{ACGPW}, which confirms the claimed equivalence and completes the proof.

\end{proof}

We close with the proof of our regularity corollary.

\begin{proof}
(Of Corollary \ref{C:1}). 

(a) This direction is based on the standard $\ell^1\hookrightarrow\ell^2$ embedding. By (\ref{DWm}) and (\ref{Hsnorm})
\begin{align*}
\|g\|^2_{DW^{\bm}}
&\sim
\sum_{\bn\in\bN_0^2}g_{\bn}^2
\prod_{i=1}^{2}(n_i+1)^{2m_i+d_i-1} 
\\
&\le c\sum_{\bn\in\bN_0^2}g_{\bn}
\prod_{i=1}^{2}(n_i+1)^{m_i+\frac{d_i-1}{2}}\le c\|T\|_{H^{\bs}}^2, 
\end{align*}
since
$$m_i+\frac{d_i-1}{2}\le 2s_i+d_i-1\Leftrightarrow m_i\le 2s_i+\frac{d_i-1}{2}, \quad i=1,2.$$

\vspace{0.2cm}

(b) Let $\boldsymbol{0}<\bs<\frac{1}{2}\big(\bm-\frac{\bd}{2}\big)$ and set
$$\bal:=\bm-2\bs-\frac{\bd}{2}+\frac{\boldsymbol{1}}{2}>\frac{\boldsymbol{1}}{2}.$$
By (\ref{Hsnorm}), and Cauchy--Schwarz inequality for series we get
\begin{align*}
\|T\|_{H^{\bs}_2}^2&\sim\sum_{\bn\in\bN_0^2}g_{\bn}
\prod_{i=1}^{2}(n_i+1)^{2s_i+d_i-1}
\\
&\le c\Big(\sum_{\bn\in\bN_0^2}\prod_{i=1}^{2}\frac{1}{(n_i+1)^{2\alpha_i}}\Big)^{1/2}\Big(\sum_{\bn\in\bN_0^2}g_{\bn}^2
\prod_{i=1}^{2}(n_i+1)^{4s_i+2(d_i-1)+2\alpha_i}\Big)^{1/2}
\\
&\le c\Big(\sum_{\bn\in\bN_0^2}g_{\bn}^2
\prod_{i=1}^{2}(n_i+1)^{2m_i+d_i-1}\Big)^{1/2}\le c\|g\|_{DW^{\bm}},
\end{align*}
thanks to the definition of $\alpha_i$, $i=1,2$ and thanks to (\ref{DWm}).
\end{proof}

\end{appendices}


\begin{thebibliography}{99}


\bibitem{Fclass} Alegría, A., Cuevas-Pacheco, F., Diggle, P., and Porcu, E. (2021). The F-family of covariance functions: A Matérn analogue for modeling random fields on spheres. Spatial Statistics, 43, 100512.


\bibitem{ABCPW}  Alegría, A., Bissiri, P. G., Cleanthous, G., Porcu, E., and White, P. (2021). Multivariate isotropic random fields on spheres: Nonparametric Bayesian modeling and $L_p$ fast approximations. Electronic Journal of Statistics, 15, 2360-2392.


\bibitem{ACGPW}  Alegría, A., Cleanthous, G., Georgiadis, A. G., Porcu, E., and White, P. A. (2024). Gaussian random fields on the product of spheres: Theory and applications. Electronic Journal of Statistics, 18(1), 1394-1435.

\bibitem{ACG2026}
Alegría, A., Cleanthous, G., and Georgiadis, A. G. (2026). Series expansion and fast simulations of multivariate isotropic random fields on the paraboloid. Computational and Applied Mathematics, 45(4), 152.


\bibitem{anderes} Anderes, E., Møller, J., and Rasmussen, J. G. (2020). Isotropic covariance functions on graphs and their edges. The Annals of Statistics, 48(4), 2478-2503.


\bibitem{apanasovich} 
Apanasovich, T. V., and Genton, M. G. (2010). Cross-covariance functions for multivariate random fields based on latent dimensions. Biometrika, 97(1), 15-30.



\bibitem{BCENP} 
Bissiri, PG., Cleanthous G., Emery, X., Nipoti, B., Porcu, E. (2022).
Nonparametric Bayesian modelling of longitudinally integrated covariance functions on spheres. Computational Statistics and Data Analysis 176, 107555.


\bibitem{caponera}
Caponera, A., and Durastanti, C. (2022). Parametric estimation for functional autoregressive processes on the sphere. Theory of Probability and Mathematical Statistics, 106, 63-83.

\bibitem{caragea}
Caragea, P. C., and Smith, R. L. (2007). Asymptotic properties of computationally efficient alternative estimators for a class of multivariate normal models. Journal of Multivariate Analysis, 98(7), 1417-1440.

\bibitem{Carron}
Carrón Duque, J., and Marinucci, D. (2024). Geometric Methods for Cosmological Data on the Sphere. Annual Review of Statistics and its Application, 11(1), 437-460.

\bibitem{CAP}
Clarke De la Cerda, J., Alegr\'ia, A., and Porcu, E. (2018). Regularity properties and simulations of Gaussian random fields on the sphere cross time. Electronic Journal of Statistics, 12(1) 399-426.

\bibitem{Cleanthous2020}
Cleanthous, G., Georgiadis, A. G., Lang, A., and Porcu, E. (2020). Regularity, continuity and approximation of isotropic Gaussian random fields on compact two-point homogeneous spaces. Stochastic Processes and their Applications, 130(8), 4873--4891.


\bibitem{CG2022}
Cleanthous, G., and Georgiadis, A. G. (2022). Product $(\alpha_1,\alpha_2)$-modulation spaces. Science China Mathematics, 65(8), 1599--1640.


\bibitem{CGW25}
G.~Cleanthous, A.~G.~Georgiadis, and P.~A.~White,
\emph{Pointwise density estimation on metric spaces and applications in seismology},
Metrika \textbf{88} (2025), no.~2, 119--148.

\bibitem{CGK26}
G.~Cleanthous, A.~G.~Georgiadis, and G.~Kyriazis,
\emph{Frame decomposition of mixed-smoothness Besov and Triebel-Lizorkin
spaces on product metric spaces associated to operators},
J. Fourier Anal. Appl. \textbf{32} (2026), Article~38.

\bibitem{CPW}  Cleanthous, Porcu, E., and White, P. A. (2021). Regularity and approximation of Gaussian random fields evolving temporally over compact two-point homogeneous spaces. TEST 30 (4), 836-860

\bibitem{Chaudhuri}
Chaudhuri, S., Barceló, M. A., Juan, P., Varga, D., Bolin, D., Rue, H., and Saez, M. (2025). Enhanced spatial modeling on linear networks using Gaussian Whittle-Matérn fields. Stochastic Environmental Research and Risk Assessment, 39(3), 1143-1158.

\bibitem{Gball}
G.~Cleanthous,
On the properties of multivariate isotropic random fields on the ball,
\emph{Theory Stoch. Process.} \textbf{28(44)} (2024), no.~1, 1--25.

\bibitem{CGP} Cleanthous, G., Georgiadis, A. G., and Porcu, E. (2022). Oracle inequalities and upper bounds for kernel density estimators on manifolds and more general metric spaces. Journal of Nonparametric Statistics, 34(4), 734-757.


\bibitem{DaiXu}  Dai, F. and  Xu, Y. (2013).  Approximation theory and harmonic analysis on spheres and balls, Springer Monographs in Mathematics, Springer.

 
\bibitem{marinucci1} 
Durastanti, C., Fantaye, Y. T., Hansen, F. K., Marinucci, D., and Pesenson, I. Z. (2014). Radial 3D-Needlets on the Unit Ball. Proceedings of the International Astronomical Union, 10(S306), 75-77.


\bibitem{EmeryProduct} Emery, X., Alegría, A., and Arroyo, D. (2021). Covariance models and simulation algorithm for stationary vector random fields on spheres crossed with Euclidean spaces. SIAM Journal on Scientific Computing, 43(5), A3114-A3134.

\bibitem{Emery2}
Emery, X., Peron, A. P., and Porcu, E. (2023). A catalogue of nonseparable positive semidefinite kernels on the product of two spheres. Stochastic Environmental Research and Risk Assessment, 37(4), 1497-1518.


\bibitem{GKPproduct} Georgiadis, A. G., Kyriazis, G., and Petrushev, P. (2023). Spaces of distributions on product metric spaces associated with operators (monograph). Dissertationes Mathematicae, p. 1-114, Issue 603, 2025.



\bibitem{GN18}
A.~G.~Georgiadis and M.~Nielsen,
\emph{Spectral multipliers on spaces of distributions associated with
non-negative self-adjoint operators},
J. Approx. Theory \textbf{234} (2018), 1--19.

\bibitem{GMP} Guella, J. C., Menegatto, V. A., and Peron, A. P. (2016). An extension of a theorem of Schoenberg to products of spheres. Banach Journal of Mathematical Analysis, 10(4), 671-685.


\bibitem{guella2}
Guella, J. C., and Menegatto, V. A. (2019). Schoenberg’s theorem for positive definite functions on products: a unifying framework. Journal of Fourier Analysis and Applications, 25(4), 1424-1446.

\bibitem{hansen} 
Hansen, L. V., Thorarinsdottir, T. L., Ovcharov, E., Gneiting, T., and Richards, D. (2015). Gaussian random particles with flexible Hausdorff dimension. Advances in Applied Probability, 47(2), 307-327.

\bibitem{Jeong} 
Jeong, J., Jun, M., and Genton, M. G. (2017). Spherical process models for global spatial statistics. Statistical Science, 32(4), 501-513.

\bibitem{kent} 
Kent, J. T., Dryden, I. L., and Anderson, C. R. (2000). Using circulant symmetry to model featureless objects. Biometrika, 87(3), 527-544.


\bibitem{KOPP}   Kerkyacharian, G., Ogawa, S., Petrushev, P., and Picard, D. (2018). Regularity of Gaussian processes on Dirichlet spaces. Constructive Approximation, 47(2), 277-320.

\bibitem{KratschmerUrusov2023}
V.~Kr\"atschmer and M.~Urusov,
A Kolmogorov--Chentsov type theorem on general metric spaces with
applications to limit theorems for Banach-valued processes,
\emph{J. Theor. Probab.} \textbf{36} (2023), 1454--1486.


\bibitem{LMX}
X. Lan, D. Marinucci, Y. Xiao,
Strong local nondeterminism and exact modulus of continuity for spherical Gaussian fields,
\emph{Stochastic Processes and their Applications}, \textbf{128} 4
(2018), 1294--1315

\bibitem{LS} Lang, A., and Schwab, C. (2015). Isotropic Gaussian random fields on the sphere: regularity, fast simulation and stochastic partial differential equations. The Annals of Applied Probability, 3047-3094.

\bibitem{leonenko}
Leonenko, N., Malyarenko, A., and Olenko, A. (2022). On spectral theory of random fields in the ball. Theory of Probability and Mathematical Statistics, 107, 61-76.


\bibitem{ma_sphere2}
Ma, C. (2012). Stationary and isotropic vector random fields on spheres. Mathematical Geosciences, 44(6), 765-778.

\bibitem{ma_sphere1}
Ma, C. (2017). Time varying isotropic vector random fields on spheres. Journal of Theoretical Probability, 30(4), 1763-1785.



\bibitem{ma_compact}
Ma, C., and Malyarenko, A. (2020). Time-varying isotropic vector random fields on compact two-point homogeneous spaces. Journal of Theoretical Probability, 33(1), 319-339.


\bibitem{ma_simplex}
Ma, C. (2023). Vector random fields on the probability simplex with metric-dependent covariance matrix functions. Journal of Theoretical Probability, 36(3), 1922-1938.

\bibitem{Ma2}
Ma,C. (2024). Bifractional Brownian motions on metric spaces. Journal of Theoretical Probability, 37(2), 1299-1332.


\bibitem{MaMetric}  Ma, C. (2025). Vector random fields on the arccos-quasi-quadratic metric space. Stochastics, 97(2), 196-225.

\bibitem{MarinucciPeccati2011}
D.~Marinucci and G.~Peccati,
\emph{Random Fields on the Sphere: Representation, Limit Theorems
and Cosmological Applications},
London Mathematical Society Lecture Note Series, vol.~389,
Cambridge University Press, Cambridge, 2011.


\bibitem{menegatto1}
Menegatto, V. (2020). Positive definite functions on products of metric spaces via generalized Stieltjes functions. Proceedings of the American Mathematical Society, 148(11), 4781-4795.


\bibitem{moller} Møller, J., and Rasmussen, J. G. (2024). Cox processes driven by transformed Gaussian processes on linear networks—A review and new contributions. Scandinavian Journal of Statistics, 51(3), 1288-1322.


\bibitem{perrin}
Perrin, O., and Meiring, W. (2003). Nonstationarity in $R^n$ is second-order stationarity in $R^{2n}$. Journal of Applied Probability, 40(3), 815-820.


\bibitem{porcujasa}
Porcu, E., Bevilacqua, M., and Genton, M. G. (2016). Spatio-temporal covariance and cross-covariance functions of the great circle distance on a sphere. Journal of the American Statistical Association, 111(514), 888-898.

\bibitem{Porcu_Royal}
Porcu, E., White, P. A., and Genton, M. G. (2023). Stationary nonseparable space-time covariance functions on networks. Journal of the Royal Statistical Society Series B: Statistical Methodology, 85(5), 1417-1440.

\bibitem{PorcuWhite2022}
Porcu, E., and White, P. A. (2022). Random fields on the hypertorus: Covariance modeling and applications. Environmetrics, 33(1), e2701.

\bibitem{Schmeisser}
H.-J. Schmeisser,
Recent developments in the theory of function spaces with dominating mixed smoothness,
in: J. Rakosnik (ed.), Proc. Conf. NAFSA-8 in Prague 2006, Inst. of Math. Acad. Sci.,
Czech Republic, pp. 145--204, Prague, 2007.

\bibitem{ST}
H.-J. Schmeisser, H. Triebel,
Topics in Fourier analysis and function spaces, Wiley, 1987.



\bibitem{Stein}
Stein, M. L. (2007). Spatial variation of total column ozone on a global scale. The Annals of Applied Statistics, 191-210. 


\bibitem{Szego} Szeg\"{o}, G., Orthogonal Polynomials. American Mathematical Society, New York (1967).


\bibitem{Triebel-1}
H. Triebel,
Theory of function spaces, Monogr. Math. vol. 78, Birkh\"{a}user, Basel, 1983.


\bibitem{Yadrenko} Yadrenko, M.\v{I}., Spectral Theory of Random Fields. Optimization Software, Inc., Publications Division, New York. Translated from the Russian (1983).




\end{thebibliography}
\end{document}